\documentclass[reqno,11pt]{amsart}
\usepackage[utf8]{inputenc}
\usepackage{graphicx}
\usepackage{slashed}
\usepackage{amscd}
\usepackage{amssymb}
\usepackage{esint}
\usepackage{enumitem}

\usepackage{pst-node}

\usepackage{tikz-cd}
\usepackage{comment}
\usepackage{amsmath}
\usepackage{dsfont}
\usepackage[mathscr]{eucal}
\ifx\makepics\undefined
\usepackage[linktocpage]{hyperref}
\else
\usepackage[pspdf=-dALLOWPSTRANSPARENCY]{auto-pst-pdf} 
\fi
\usepackage{epsfig}
\usepackage{pstricks}
\usepackage{pst-all}

\numberwithin{equation}{section}
\allowdisplaybreaks[1]
\definecolor{labelkey}{gray}{.65}

\newtheorem{Def}{Definition}[section]
\newtheorem{Thm}[Def]{Theorem}

\newtheorem{Prp}[Def]{Proposition}
\newtheorem{Lemma}[Def]{Lemma}
\newtheorem{Remark}[Def]{Remark}

\newtheorem{Corollary}[Def]{Corollary}
\newtheorem{Example}[Def]{Example}

\newcommand{\Thanks}{\vspace*{.5em} \noindent \thanks}
\newcommand{\beq}{\begin{equation}}
\newcommand{\eeq}{\end{equation}}
\newcommand{\Proof}{\begin{proof}}
\newcommand{\QED}{\end{proof} \noindent}
\newcommand{\QEDrem}{\ \hfill~$\Diamond$}

\newcommand{\R}{\mathbb{R}}
\newcommand{\1}{\mathds{1}}

\newcommand{\N}{\mathbb{N}}

\renewcommand{\H}{\mathscr{H}}

\newcommand{\bep}{\begin{pmatrix}}
\newcommand{\enp}{\end{pmatrix}}

\newcommand{\F}{{\mathscr{F}}}

\renewcommand{\L}{{\mathcal{L}}}

\newcommand{\Lin}{\text{\rm{L}}}

\newcommand{\scrM}{\myscr M}

\DeclareFontFamily{OT1}{rsfso}{}
\DeclareFontShape{OT1}{rsfso}{m}{n}{ <-7> rsfso5 <7-10> rsfso7 <10-> rsfso10}{}
\DeclareMathAlphabet{\myscr}{OT1}{rsfso}{m}{n}

\DeclareMathOperator{\supp}{supp}

\newcommand{\bitem}{\begin{itemize}[leftmargin=2em]}
\newcommand{\eitem}{\end{itemize}}

\title{Regularized measure convergence of closed Riemannian manifolds}

\author[F.\ Finster]{Felix Finster}
\address{Fakult\"at f\"ur Mathematik \\ Universit\"at Regensburg \\ D-93040 Regensburg \\ Germany}
\email{finster@ur.de}

\author[N.\ Kamran]{Niky Kamran}
\address{Department of Mathematics and Statistics \\ McGill University \\ Montr{\'e}al \\ Canada}
\email{niky.kamran@mcgill.ca}

\author[M.\ van den Beld-Serrano]{Marco van den Beld-Serrano \\ \\ December 2026}
\address{Fakult\"at f\"ur Mathematik \\ Universit\"at Regensburg \\ D-93040 Regensburg \\ Germany}
\email{Marco.van-den-Beld-Serrano@ur.de}

\begin{document}
\begin{abstract}
We introduce a novel notion of convergence, termed \emph{regularized measure (RM) convergence}, which in particular is well suited for closed Riemannian manifolds equipped with low regularity metrics (measurable and a.e.\ bounded). Following the concept of Riemannian fermion systems, the geometry is encoded in terms of a measure on a set of operators on a Hilbert space. It is specified in which sense the geometry can be reconstructed from the measure. We establish uniqueness of RM limits under specific assumptions and provide sufficient conditions for RM convergence. Various examples are presented which compare this notion of convergence with other relevant ones. 
\end{abstract}

\maketitle

\tableofcontents

\section{Introduction}

The study of convergence of sequences of manifolds has a long history in Riemannian geometry. Prominent examples include Gromov-Hausdorff convergence~\cite{Gromov}, Cheeger-Gromov convergence~\cite{Cheeger}, intrinsic flat convergence~\cite{Sormani_Wenger} and~$L^{p}$ convergence of metric tensors (see \cite{Clark} or \cite{Allen_Sormani2019,Allen_Sormani2020} for a survey). 
Another influential approach to the study of convergence of Riemannian manifolds is to exploit some of the spectral properties of the Laplacian; for example, by introducing a notion of \emph{spectral distance} between Riemannian manifolds as in \cite{BBG} or \cite{KK1,KK2} (for a generalization of these results to metric measure spaces, see \cite{Honda}).
A further noteworthy approach is the study of the convergence of spectral structures in~\cite{Kuwae_Shioya}.

The goal of this paper is to propose and study
a novel notion of convergence for closed Riemannian manifolds (by closed
we always mean compact without boundary).
Our notion is inspired by causal fermion systems (see for example the
recent textbook~\cite{intro}), where a central idea
is to encode the geometry in a measure on a set of operators on a Hilbert space.
In the setting of Riemannian geometry considered here, this idea has been implemented
through the notion of a Riemannian fermion system~\cite{Finster_Kamran},
making it possible to work with the Laplacian.

Our main objective is to cover sequences of closed Riemannian manifolds whose metric is of low regularity. More precisely, we consider metrics which are only measurable and a.e.\ bounded. Another feature of our approach is that we
work exclusively with compact subsets of the spectrum. It therefore suffices
to consider spectral estimates for a finite number of eigenfunctions, rather than
heat kernel methods which make it necessary to also control the asymptotics
for large values of the spectral parameter.

We now outline our general setup.
The basic objects underlying our notion of convergence are \emph{regularized measure (RM) triples}~$(X,\H,\rho)$ consisting of
\begin{align*}
    \begin{cases}
    &(X, \mu) \quad \textrm{topological space}\\
    &\H\quad \textrm{separable Hilbert space}\\
    &\rho\quad \textrm{finite Borel measure on } \F:=\{A\in \Lin(\H)\;|\; \textrm{rank}(A)\leq 1, A\geq 0\} \:.
    \end{cases}
\end{align*}
Given two RM triples, we also introduce a notion of \emph{unitary equivalence} (cf.\ Definition~\ref{def:unitary_equiv}) as follows: two triples~$(X_1, \H_1, \rho_1)$ and~$(X_2, \H_2, \rho_2)$ are unitary equivalent if there exists a unitary map~$U : \H_{1}\to \H_2$ such that
\[ \Phi_{\ast}\rho_{1}=\rho_{2}, \quad \textrm{with}\quad \Phi: \Lin(\H_{1})\to \Lin(\H_{2}),\quad \Phi(A):=UAU^{-1}\;. \]
More specifically, starting from a closed Riemannian manifold~$(M,g)$ whose metric is \emph{rough} (i.e., measurable and essentially from above and below, cf.~\cite{Bandara}) one can construct an RM triple through the following choices,
\begin{align*}
    \begin{cases}
        & X:=M\\
        & \H:=L^{2}(M,g)\\
        &\rho^{f}:=(F^{f})_{\ast}\mu_{g}, \quad \textrm{with}\quad  F^{f}: M\to \F,\; F^{f}(x):=(R^{f}(x))^{\ast}(R^{f}(x))\\
        &R^{f}:=f(\Delta_{g}):\H\to C^{0}(M) \:.
    \end{cases}
\end{align*}
where~$\mu_{g}$ denotes the measure induced by the metric~$g$,~$R^{f}(x):\H\to \R$ is given by~$R^{f}(x)u:=(R^{f}u)(x)$ for any~$x \in M$, and~$\Delta_{g}$ denotes the Laplacian operator, being self-adjoint with domain~$D(\Delta_{g})\subset H^{1}(M)$.
Here~$f\in C_{c}(\R)$ is a continuous and compactly supported function,
and the operator~$f(\Delta_g)$ is the bounded function obtained from the functional
calculus.
We refer to such an RM triple as \emph{induced by~$(M,g)$} 
for a given function~$f$ (for details see Definition~\ref{def:RM_triple}).

The choice of the Laplacian in the above setup can be understood from the fact
that it is the simplest and most natural geometric operator on a Riemannian manifold.
Moreover, the Laplacian has nice properties which will be of central importance
for our constructions:
In the first place, it is a self-adjoint operator with a discrete spectrum even for rough metrics. Secondly, the fact that~$R_f$ is well-defined (in particular, that it maps into~$C^{0}(M)$) relies heavily on the elliptic regularity theory for~$\Delta_{g}$. Furthermore, the spectrum of the Laplacian has nice stability properties under perturbations of the metric.

The above notions depend on the choice of a function~$f \in C_c(\R)$.
It is useful to consider {\em{families}} of RM triples~$(M, \H, (\rho^f)_{f \in C_c(\R)})$
induced by a Riemannian manifold~$(M,g)$.
We say that two families~$(M_1, \H_1, (\rho^f_1)_{f \in C_c(\R)})$ and~$(M_2, \H_2, (\rho^f_2)_{f \in C_c(\R)})$ are {\em{unitarily equivalent}} if there exists a unitary map~$U : \H_{1}\to \H_2$ such that 
\[ \Phi_{\ast}\rho^f_{1}=\rho^f_{2}\qquad \text{for all~$f \in C_c(\R)$} \]
(where again~$\Phi(A)=UAU^{-1}$).

We now state a reconstruction theorem, being one of our main results (for more details see Theorem~\ref{prop:reconstruction}):
\begin{Thm}
    Let~$(M_{1},g_{1})$ and~$(M_{2},g_{2})$ be smooth connected closed Rie\-mann\-ian manifolds. We consider two families of induced RM triples~$(M_{1},\H_{1},(\rho^{f}_{1})_{f\in C_{c}(\R)})$ and~$(M_{2},\H_{2},(\rho^{f}_{2})_{f\in C_{c}(\R)})$. These families
    are unitarily equivalent if and only if~$(M_{1},g_{1})$ and~$(M_{2},g_{2})$ are isometric.
\end{Thm}

After these preparations, we can now 
introduce our notion of regularized measure (RM) convergence. 
\begin{Def}
A sequence~$((M_{n},\H_{n},(\rho^{f}_{n})_{f\in C_{c}(\R)}))_{n\in\N}$ {\bf{converges in the RM sense}} to
~$(X,\H,(\rho^{f})_{f\in C_{c}(\R)})$ if there exist unitary operators~$U_{n}: \H_{n}\to \H$ such that
\begin{align*}
    (\Phi_{n})_{\ast}\rho^{f}_{n}\to \rho^{f} \;\textrm{weakly} \qquad
     \text{for all~$f \in C_c(\R)$}
\end{align*}
with~$\Phi_{n}: \Lin(\H_{n})\to \Lin(\H),\; \Phi_{n}(A):=U_{n}AU^{-1}_{n}$.

If the family of limiting RM triples is induced by a rough closed Riemannian manifold~$(M,g)$, we say that the sequence of manifolds~$(M_{n},g_{n})$ converges to~$(M,g)$ in the RM sense.
\end{Def} \noindent
It is important to remark that we work with weak convergence (rather than vague
convergence); see Remark~\ref{remvague}. We also point out that,
by our assumption that the Hilbert space~$\H$ is separable, weak convergence of the sequence of measures~$(\Phi_{n})_{\ast}\rho^{f}_{n}$ is equivalent to convergence with respect to the Prokhorov metric~$d_{P}$ (see Lemma~\ref{lem:metric} and~\eqref{eq:Prokhorov_metric}).

Concerning uniqueness of RM limits, if a sequence converges in the RM sense to two
families of RM triples induced by rough closed Riemannian manifolds, then these limits are unitarily equivalent. The precise statement of this result as follows (for details see Theorem~\ref{theo:unique}).
\begin{Thm} \label{theo:unique-prelim}
    Let~$(  M_{n},\H_{n},(\rho^{f}_{n})_{f\in C_{c}(\R)})$ be a sequence of RM triples converging in the RM sense to the triples 
    \begin{align*}
    (M,\H_{M},(\rho_{M}^{f})_{f\in C_{c}(\R)}) \quad &\textrm{along}\quad (U_{M,n})_{n\in\N}\quad \textrm{with }U_{M,n}: \H_{n}\to \H_{M}\\
    (N,\H_{N},(\rho_{N}^{f})_{f\in C_{c}(\R)}) \quad &\textrm{along}\quad (U_{N,n})_{n\in\N}\quad \textrm{with }U_{N,n}: \H_{n}\to \H_{N}
    \end{align*}
    induced, respectively, by rough closed Riemannian manifolds~$(M,g_{M})$ and~$(N,g_{N})$. Then, the two limiting RM triples are unitarily equivalent.
\end{Thm} \noindent
We remark that, in the general case when the limits are {\em{not}} induced by manifolds,
there still is a weaker notion of uniqueness of RM limits (see Lemma~\ref{lem:uniqueness}).

Furthermore, we address the question of what are sufficient conditions on a sequence of rough closed Riemannian manifolds to converge in the RM sense to a manifold. As the next result shows (for details see Theorem~\ref{theo:C0conv_RMconv} and Corollary~\ref{cor:C0conv_RMconv}),
it suffices to assume uniform roughness (meaning that there exists a uniform bound from above and below for the sequence of metrics; see Definition~\ref{def:uniform_conv})
  as well as convergence in measure, which is equivalent to~$L^{p}$ convergence for uniformly rough metrics (see Remark~\ref{rem:Lpconv}).

\begin{Thm}
    Let~$(M_{n},g_{n})$ be a sequence of closed Riemannian manifolds converging in measure with uniform roughness to~$(M,g)$. Then the sequence~$(M_{n},g_{n})$ converges to~$(M,g)$ in the RM sense.
\end{Thm}

The paper is organized as follows. In Section~\ref{secsetup} we introduce the
basic notions and fix our notation.
After introducing the class of rough Riemannian metrics and convergence
in measure (Section~\ref{secregriemann}), we recall basic spectral properties
of the Laplacian and its connection to the Dirichlet energy for rough metrics
(Section~\ref{sec:Laplacian}). In Section~\ref{sec:RMconv} we introduce
the notion of RM convergence and prove a few preliminary results.
In Section~\ref{secRM} we study RM convergence of Riemannian manifolds.
In Section~\ref{secunique} we show in the smooth setting that a family of RM triples determines the Riemannian metric up to isometries.
Moreover, we prove in the rough setting that an RM limit which is induced by a Riemannian manifold is unique up to unitary equivalence.
In Section~\ref{sec:compact_setting} we provide sufficient conditions
for RM convergence of a sequence of rough Riemannian manifolds.
in Section~\ref{sec:examples}, RM convergence is compared to other important notions of convergence. We provide examples of sequences which illustrate the difference
between RM convergence and volume convergence, convergence in measure, in the Gromov-Hausdorff sense, and with respect to the spectral distance as considered in~\cite{BBG}.
Section~\ref{sec:discussion}) concludes the paper with a brief discussion and outlook.
In particular, we explain how our notions can be adapted to the study of
limits of Lorentzian manifolds.
Finally, Appendix~\ref{sec:preliminaries} supplements the necessary background in measure theory.

\section{The setup} \label{secsetup}
\subsection{Regularity of the Riemannian metrics} \label{secregriemann} \hfill

\vspace{0.2cm} 
In this paper, we always restrict attention to
smooth closed and connected manifolds without boundary,
endowed with a Riemannian metric belonging to a specific class of low-regularity metrics introduced in~\cite{Bandara} (see also \cite{Bandara_Bryan}). We present them in the following definition together with the notion of convergence in measure for Riemannian metrics (see \cite[Definition 2.21]{Clark}).

\begin{Def}\label{def:uniform_conv}\hfill
    \begin{itemize}[leftmargin=1.2em]
        \item A closed Riemannian manifold~$(M,g)$ is {\bf{rough}} if~$g$ is measurable and if there exist a smooth metric~$h$ on~$M$ together with constants~$C,C'>0$ such that
\begin{align}\label{eq:ellipticity_condition}
        C h\leq g\leq C' h \quad\textrm{a.e.}
    \end{align}
    \item A sequence of closed Riemannian manifolds~$\big((M_{n},g_{n}) \big)_{n\in\N}$  {\bf{converges in measure}} to~$(M,g)$ if the metrics~$(g_{n})_{n\in\N}$ and~$g$ are measurable, and if there exist a smooth Riemannian metric~$h$ on~$M$ and
diffeomorphisms~$\varphi_{n} : M_{n}\to M$ such that for any~$\varepsilon>0$
\[ \lim_{n\to\infty}\mu_{h} \Big( \big\{x\in M: |(\varphi_{n})_{\ast}g_{n}-g|_{h}>\varepsilon
    \big\} \Big)=0 \:. \]

The sequence is said to {\bf{converge in measure with uniform roughness}} if, in addition, there exist constants~$C,C'>0$ such that
\begin{align}\label{eq:uniform_rough}
    C h\leq (\varphi_{n})_{\ast}g_{n}\leq C' h \quad\textrm{a.e.}
\end{align}
for every~$n\in\N$.

If~$M_{n}=M$, the above conditions have to hold with~$\varphi_{n}$ the identity on~$M$.
    \end{itemize}
\end{Def}
For simplicity, whenever the manifold is fixed (i.e.\ if~$M_{n}=M$), we say that~$(g_{n})_{n\in \N}$ converges in measure to~$g$ (with or without uniform roughness). Moreover, in case we consider a sequence of varying manifolds, of definition of uniform roughness 
requires that the sequence converges in measure.
If, however, the manifold is fixed, we shall treat both properties (convergence in measure and uniform roughness) independently. We also remark that uniformly rough sequences of metrics have similarities to \emph{amenable} subsets of the space of Riemannian metrics on a (fixed) closed manifold as studied in \cite[Definition 3.1 and Lemma 3.8]{Clark2013} and \cite[Definition 2.11]{Clark}.

By \cite[Lemma 2.22]{Clark}, convergence in the~$\mu_{h}$-measure implies convergence in any other finite Borel measure~$\nu$ which is absolutely continuous with respect to~$\mu_{h}$. Therefore, it is independent of the fixed background Riemannian metric, and we will simply refer to this as convergence in measure of the sequence of Riemannian metrics.

We point out that, if a sequence of uniformly rough closed Riemannian manifolds~$((M_{n},g_{n}))_{n\in\N}$ converges in measure to~$(M,g)$ with uniform roughness, then the latter is again rough. Indeed, convergence in measure implies the existence of a subsequence of metrics~$(g_{n_{k}})_{k\in\N}$ (and associated diffeomorphisms~$(\varphi_{n_{k}})_{k\in\N}$) such that~$(\varphi_{n_{k}})_{\ast}g_{n_{k}}$ converges a.e.\ to~$g$
(cf.~\cite[Theorem 1.1.11]{Grafakos}). Moreover, by uniform roughness,~$(\varphi_{n_{k}})_{\ast}g_{n_{k}}$ satisfies~\eqref{eq:uniform_rough} a.e.\ for every~$k\in\N$ and, passing to the limit, one sees that also~$g$ satisfies this inequality.

Given a measurable Riemannian metric~$g$ and its associated volume measure~$\mu_{g}$, the following function spaces will be relevant in this paper: the space of square integrable functions~$L^{2}(M,g)$ and Sobolev functions~$H^{1}(M,g)$, with associated scalar products~$(\cdot,\cdot)_{L^{2}(M,g)}$ and~$(\cdot,\cdot)_{H^{1}(M,g)}$. All functions will be assumed to be real-valued, although the presented results extend to complex valued functions.

Note that, even if the metric~$g$ is only measurable, the space~$L^{2}(M,g)$ is complete. Also the Sobolev space~$H^{1}(M,g)$ is well-known to be complete if the metric is smooth. However, if the metric is only measurable, completeness might fail. Note that \cite[Theorem 1.11]{Kufner_Opic} provides sufficient conditions on weights (a.e.\ non-negative locally integrable functions) that guarantee completeness of the corresponding weighted Sobolev spaces. Moreover, if the measurable metric~$g$ satisfies the above roughness condition~\eqref{eq:ellipticity_condition}, then the corresponding Sobolev space~$H^{1}(M,g)$ is complete: by \cite[Proposition 3.18]{Bandara}, the Sobolev norms associated to the measurable metric~$g$ and to the smooth metric~$h$ are equivalent and so~$H^{1}(M,g)=H^{1}(M,h)$ (and~$H^{1}(M,h)$ is complete). Moreover, the Rellich-Kondrachov theorem, i.e.\ compactness of the embedding~$L^{2}(M,g)\hookrightarrow H^{1}(M,g)$ still holds. Note that the roughness condition is clearly stronger than the one given in \cite{Kufner_Opic} guaranteeing completeness of the corresponding Sobolev spaces.

As discussed in the following remark, on a fixed closed manifold and assuming metrics which are bounded a.e.\ from above (as in the uniform roughness condition~\eqref{eq:ellipticity_condition}), convergence in measure of a sequence of Riemannian metrics is equivalent to~$L^{p}$ convergence (in the spirit of \cite[Section 2.6]{Allen_Sormani2020}, see also \cite[Convention 2.2]{Clark}) for any~$p\in[1,\infty)$.

\begin{Remark}\label{rem:Lpconv}\rm{
    We recall Vitali's theorem (\cite[Theorem 4.5.4]{Bogachev} or \cite[Theorem 2.26]{Clark}) from measure theory: given a finite measure space~$(X,\mu)$, a measurable function~$f$ on~$X$ and a sequence of integrable functions~$(f_{n})_{n\in\N}$, the following statements are equivalent:
    \begin{itemize}[leftmargin=2em]
        \item~$f_{n}\to f$ in~$L^{1}(X,\mu)$.
        \item~$(f_{n})_{n\in\N}$ is uniformly integrable and~$f_{n}\to f$ in measure.
    \end{itemize}
    This result implies that, for measurable metrics on closed manifolds bounded uniformly from above, convergence in measure is equivalent to convergence in~$L^{p}$ (for any~$p\in[1,\infty)$). For completeness, in the remainder of this remark we give a detailed proof of this statement: Since~$M$ is closed, we may restrict our attention to finite measure spaces. Then the sequence~$(|f_{n}|^{p})_{n\in \N}$ with~$f_{n}: M\to \R$ given by
    \begin{align*}
        f_{n}(x):=|g_{n}(x)-g(x)|_{h}\;,
    \end{align*}
    has uniformly absolutely continuous integrals (cf.\ \cite[Definition 4.5.2]{Bogachev}). 
    Indeed, let~$C>0$ be a constant such that~$|g_{n}|_{h},|g|_{h}\leq C$. By the triangle inequality, for any~$p\in[1,\infty)$ and any measurable subset~$E\subset M$ we have that
\[ \int_{E}|f_{n}(x)|^{p}d\mu_{h}\leq (2C)^{p}\mu_{h}(E) \:. \]
    Therefore, for each~$\varepsilon>0$ there exists a~$\delta=\varepsilon(2C)^{-p}$ such that for every measurable~$E\subset M$ with~$\mu_{h}(E)<\delta$ the above integral is smaller than~$\varepsilon$ for every~$n\in\N$. Thus, the sequence~$(|f_{n}|^{p})_{n\in\N}$ has uniformly absolutely continuous integrals and as it is bounded in~$L^{1}(M,h)$, uniform integrability follows from \cite[Proposition 4.5.3]{Bogachev}. So, Vitali's theorem implies for uniformly rough sequences of metrics that convergence in measure and in~$L^{p}$ (for finite~$p$) are equivalent. \hfill \QEDrem
}\end{Remark}

\subsection{Properties of the Laplacian}\label{sec:Laplacian}\hfill
    
    \vspace{0.2cm} Let~$(M,g)$ be a rough closed Riemannian manifold. We consider the following Dirichlet energy,
\beq \label{eq:Dirichlet_energy}
\begin{split}
    F_{g} &: H^{1}(M,g)\times H^{1}(M,g)\to \R\;, \\
    F_{g}(v,u) &:=\!\int_{M}\!\!g(dv,du)d\mu_{g}=(du,dv)_{L^{2}(M,g)} \:.
\end{split}
\eeq
    The Dirichlet energy can be used to define the Laplacian. Moreover, for a smooth metric~$g$, the Laplacian~$\Delta_{g}$ is a self-adjoint operator (with respect to~$(\cdot,\cdot)_{L^{2}(M,g)}$) with domain~$D(\Delta_{g})=H^{2}(M,g)$. It has a non-negative discrete spectrum
and, in local coordinates, can be expressed as follows,
\[ \Delta_{g}=-\frac{1}{\sqrt{\det(g)}}\partial_{i} \Big( \sqrt{\det(g)}g^{ij}\partial_{j} \Big) \:. \]
(we use the sign convention where the Laplacian has a non-negative spectrum).
However, in our rough setting, this formula is ill-defined.
Instead, as observed in \cite[page 7]{Bandara_Bryan} and \cite[page 14]{Bandara_et_al}, it is still true that the Laplacian is the unique densely defined self-adjoint non-negative operator~$\Delta_{g}$ with domain~$D(\Delta_{g})\subset H^{1}(M,g)$ defined by 
        \begin{align}\label{eq:weak_definition_Laplacian}
            (u,\Delta_{g}v)_{L^{2}(M,g)}:=F_{g}(u,v)
        \end{align}
    for every~$u\in H^{1}(M,g)$ and~$v\in D(\Delta_{g})$. The aforementioned authors consider spaces of complex-valued functions. Since we consider real valued functions, the statement simply follows from noting that~$F_{g}$ is a symmetric non-negative densely defined closed bilinear form. Closedness means that~$H^{1}(M,g)$ is complete with respect to the form-scalar product~$(\cdot,\cdot)_{F_{g}}$ given by
    \begin{align*}
        (u,v)_{F_{g}}:=F_{g}(u,v)+(u,v)_{L^{2}(M,g)}=(u,v)_{H^{1}(M,g)}\:.
    \end{align*}
    Then, \cite[Theorem 1.3.1, Corollary 1.3.1]{Fukushima_et_al} yields existence and uniqueness of the self-adjoint operator~$\Delta_{g}$.
    
 Furthermore, in \cite[Proposition 3.2]{Bandara_et_al} it is proven that for rough metrics the Laplacian still has a discrete spectrum (and non-negative, by the non-negativity of~$\Delta_{g}$). This implies existence of an orthonormal basis of~$L^{2}(M,g)$ consisting of eigenfunctions of~$\Delta_{g}$ (cf.\ \cite[Proposition 5.12]{Schmudgen}). Alternatively, discreteness of the spectrum can be seen from the following argument: Equation~\eqref{eq:weak_definition_Laplacian} implies that
    \begin{align*}
        &(u,\Delta_{g}u)_{L^{2}(M,g)}:=F_{g}(u,u)=\|u\|_{H^{1}(M,g)}^{2}-\|u\|_{L^{2}(M,g)}^{2}
    \end{align*}
    for any~$u\in D(\Delta_{g})$ and thus 
    \begin{align*}
        \|u\|_{H^{1}(M,g)}^{2}&\leq \|u\|_{L^{2}(M,g)}^{2}+\|u\|_{L^{2}(M,g)}\|\Delta_{g}u\|_{L^{2}(M,g)}\leq \frac{3}{2}\|u\|_{L^{2}(M,g)}^{2}+\frac{1}{2}\|\Delta_{g}u\|_{L^{2}(M,g)}^{2}\\
        &\leq \frac{3}{2}\|u\|_{\Delta_{g}}^{2}
    \end{align*}
    where we used that~$ab\leq \frac{1}{2}(a^{2}+b^{2})$ and~$\|\cdot\|_{\Delta_{g}}: D(\Delta_{g})\to[0,\infty)$ denotes the graph-norm associated to~$\Delta_{g}$. Thus,~$(D(\Delta_{g}),\|\cdot\|_{\Delta_{g}})$ embeds continuously into~$H^{1}(M,g)$ and, by Rellich-Kondrachov, compactly in~$L^{2}(M,g)$, which implies that the spectrum of~$\Delta_{g}$ is discrete (cf.\ \cite[Proposition 5.12]{Schmudgen}). \hfill \QEDrem

Furthermore, self-adjointness of the Laplacian can now be used to construct a regularization operator. Recall that~$C_{c}(\R)$ denotes the space of continuous functions~$f: \R\to \R$ with compact support.

\begin{Lemma}\label{lem:regularization_op}Let~$(M,g)$ be a rough closed Riemannian manifold,~$\Delta_{g}$ the associated Laplacian and~$f\in C_{c}(\R)$. Then, there exists an~$\alpha\in(0,1)$ such that the following operator maps to the H\"older continuous functions,
\[ R^{f} : L^{2}(M,g)\to C^{0,\alpha}(M),\quad R^{f}u:=f(\Delta_{g})u\;. \]
In particular,~$R^{f}$ is a bounded linear operator.
\end{Lemma}

\begin{proof}
    Let~$(u_{j})_{j\in\N}$ be an orthonormal basis of~$L^{2}(M,g)$ consisting of eigenvectors of~$\Delta_{g}$. In particular, the eigenvectors satisfy the weak eigenvalue equation which, in local coordinates and in the usual divergence form
    \begin{align*}
        \partial_{i} \big( \sqrt{\det(g)} \,g^{ij}\, \partial_{j}u_{k} \big)+\lambda_{k}\sqrt{\det(g)}\,u_{k}=0\;.
    \end{align*}
    It is a uniformly elliptic PDE. Since the metric~$g$ is measurable and satisfies the roughness condition~\eqref{eq:ellipticity_condition}, and~$M$ is closed it follows that the metric coefficients (and thus the highest order coefficients of the PDE) are in~$L^{\infty}(M)$. In order to apply the De Giorgi-Nash-Moser regularity result (see \cite[Theorem 4.13]{Han_Lin} or \cite[Theorem 4.6]{Citti} for the version without lower-order terms), it suffices that, locally, the coefficients of the zero-order term are in~$L^{n}(M)$. This follows again from essential boundedness of the metric coefficients and compactness of~$M$. Hence, there exists an~$\alpha_{j}\in(0,1)$ such that~$u_{j}\in C^{0,\alpha_{j}}(M)$. By the spectral theorem ($\Delta_{g}$ is self-adjoint) we have that~$R^{f}u_{j}=f(\lambda_{j})u_{j}$ and thus
    \begin{align}\label{eq:reg_operator}
         R^{f}v=f(\Delta_{g})\:v=\sum_{j=1}^{\infty}f(\lambda_{j})(v,u_{j})_{L^{2}(M,g)} \:u_{j}=\sum_{j=0}^{N-1}f(\lambda_{j})(v,u_{j})_{L^{2}(M,g)}\:u_{j} \:,
    \end{align}
    where~$v\in L^{2}(M,g)$ and we used that, since the support of~$f$ is compact, only~$N$ eigenvalues (with~$N\in\N$) contribute to the above sum. The sum of finitely many~$\alpha$-Hölder continuous functions (with~$\alpha:=\min_{j\leq N}\{\alpha_{j}\}>0$) is again a Hölder continuous function, proving that~$R^f$ is well-defined.
    
    Linearity of~$R^{f}$ is immediate from~\eqref{eq:reg_operator}, whereas boundedness follows from the Cauchy-Schwarz inequality,~$L^{2}$-orthonormality of~$(u_{j})_{j\in\N}$ and the finiteness of the sum,
    \begin{align*}
        \|R^{f}v\|_{C^{0,\alpha}(M)}&\leq \sum_{j=0}^{N-1}|f(\lambda_{j})|\|u_{j}\|_{C^{0,\alpha}(M)}\|v\|_{L^{2}(M,g)}=C\|v\|_{L^{2}(M,g)} \:,
    \end{align*}
    where~$C<\infty$ is a constant.
\end{proof}

\subsection{Regularized measure convergence}\label{sec:RMconv}\hfill

\vspace{0.2cm}

We introduce the following concepts inspired from causal fermion systems.
Given a separable Hilbert space~$\H$, we always endow~$\Lin(\H)$ with the topology induced from the operator norm. We denote the set of all positive semi-definite operators of rank at most one by
\beq \label{Fdef}
\F:=\{A\in \Lin(\H)\;|\; \textrm{rank}(A)\leq 1, A\geq 0\} \subset \L(\H) \:.
\eeq
Let~$\rho$ be a finite Borel measures on~$\F$.
Then its support $Y:=\supp \rho$ is a topological space
(endowed with the relative topology induced from~$\Lin(\H)$).
In the setting of Riemannian fermion systems introduced in~\cite{Finster_Kamran},
one considers~$X$ as the base space. Here we want to extend this setting
in such a way that we associate a whole family of measures to the same base space.
To this end, it is preferable to take a topological measure space~$(X, \mu)$
as the starting point and to consider a continuous mapping~$F : X \rightarrow \F$.
Taking~$\rho:= F_* \mu$ as the push-forward, we get back to the original setting.
Moreover, starting from~$X$ generalizes the setting (as one sees by choosing~$X=Y$
and~$F$ as the inclusion map).

More concretely, the family of measures will be described by a family of
mappings~$F : X \rightarrow \F$. For convenience, we will always parametrize
the family by compactly supported functions in~$C_c(\R)$.
\begin{Def} Let~$(X, \mu)$ be a topological measure space and~$(\H, ( \cdot, \cdot)_\H)$
a separable Hilbert space. Given a function~$f \in C_c(\R)$, we choose a continuous mapping~$F^f \in C(X, \F)$ (with~$\F$ as in~\eqref{Fdef}).
Then the triple~$(X,\H,\rho^{f})$
with~$\rho^f := (F^f)_* \mu$ is referred to as an {\bf{RM triple}}.
Choosing a mapping~$f \in C_c(\R) \mapsto F^f \in C(X, \F)$, we refer
to the resulting family of RM triples by~$\big((X,\H,(\rho^{f})_{f \in C_c(\R)} \big)$
as an {\bf{RM family}}.
\end{Def} \noindent
We state this definition in a very general form in order to allow for situation
where the limit of a sequence of manifolds is a more general object
(see Example~\ref{exdirac}). Moreover, this level of generality is 
of advantage in view of the potential applications to Lorentzian manifolds (see the outlook in Section~\ref{sec:discussion}).

Here we are mainly interested in the situation where~$X$ is a {\em{smooth closed
Riemannian manfold with rough metric}}. Moreover, for simplicity, we construct the mapping~$F^f$ from the {\em{Laplacian}}. 
With this in mind, we restrict our attention throughout to {\em{finite measures}}.
This leads to the following specialization of the above
notions.
\begin{Def}\label{def:RM_triple}
Given a function~$f \in C_c(\R)$, 
the {\bf{RM triple}}~$(M,\H,\rho^{f})$ is {\bf{induced}} by the closed Riemannian manifold~$(M,g)$ if
\begin{align*}
    \begin{cases}
        & \H:=L^{2}(M,g)\\
        &\rho^{f}:=(F^{f})_{\ast}\mu_{g}, \quad \textrm{with}\quad  F^{f}: M\to \F,\; F^{f}(x):=(R^{f}(x))^{\ast}(R^{f}(x))\\
        &R^{f}=f(\Delta_{g}) \:,
    \end{cases}
\end{align*}
where~$\mu_{g}$ denotes the measure induced by the metric~$g$ and~$R^{f}(x):\H\to \R$ is given by~$R^{f}(x)u:=(R^{f}u)(x)$. Likewise, $\big((M,\H,(\rho^{f})_{f \in C_c(\R)} \big)$
is referred to as the {\bf{RM family induced}} by~$(M,g)$.
\end{Def} \noindent
As already mentioned, our definition of RM triple resembles the one of \emph{Riemannian fermion system of spin dimension one} in \cite[Definition 2.1]{Finster_Kamran}, and the one of \emph{correlation geometry} in \cite[Definition 2.1]{Paganini}. 
In this context, the operator~$F^f$ is referred to as the
{\em{local correlation operator}} corresponding to the {\em{regularization operator}}~$R^f$.

It follows from Lemma~\ref{lem:regularization_op} that the
local correlation operator is well-defined (in particular, it maps into the space of bounded linear operators). Our assumption that 
the Hilbert space is separable plays a very important role in our results since it guarantees that the weak topology on the space of finite measures on~$\F$ is induced by a metric:
\begin{Lemma}\label{lem:metric}
The set~$\F \subset \Lin(\H)$ is a complete separable metric space (equipped with the operator norm). Moreover, the weak topology on the corresponding space of finite Borel measures is induced by the Prokhorov metric~$d_{P}$ defined in~\eqref{eq:Prokhorov_metric}.
\end{Lemma}
\begin{proof} The completeness of~$\F$
follows from the fact that it is a closed subset of the Banach space~$\Lin(\H)$.
We now show that~$\F$ has a countable dense subset (i.e.\ that it is separable). For this purpose, consider the following map
    \begin{align*}
        f : \H\to\F , \quad v\mapsto f_{v},\quad \textrm{with } f_{v}(u):=(v,u)_{\H} \:v
    \end{align*}
    The function~$f$ is continuous. Indeed, let~$u,v,w\in\H$. Then, the triangle inequality and Cauchy-Schwarz yield
    \begin{align*}
        \big\| (f_{v}-f_{w})(u) \big\|_{\H}&= \big\|(v,u)_{\H}\:v-(w,u)_{\H}\: w \big\|_{\H}
        \leq \big\|(v,u)_{\H}\:(v-w)\big\|+\big\| (v-w,u)_{\H}\: w \big\|_{\H} \\
        &\leq \|u\|_{\H}\: \|v-w\|_{\H}\: \big(\|v\|_{\H}+\|w\|_{\H} \big) \\
        \|(f_{v}-f_{w})\|_{\Lin(\H)}&\leq \|v-w\|_{\H} \:\big(\|v\|_{\H}+\|w\|_{\H} \big) \:,
    \end{align*}
showing that~$\|(f_{v}-f_{w})\|_{\Lin(\H)}\to0$ as~$v\to w$. Moreover,~$f$ is surjective since any positive semi-definite operator~$A$ with rank lower or equal than~$1$ can be expressed for any~$u\in\H$ as~$Au=(v,u)_{\H}v$ with~$v\in\H$.
    
    Since~$\H$ is separable and~$f$ is continuous and surjective, it maps countable dense subsets of~$\H$ to countable dense subsets of~$\F$. Hence,~$\F$ is a complete separable metric space and by \cite[Corollary A.2.5.II]{Daley_Vere_Jones} (see also \cite[Theorem 8.3.2]{Bogachev} or \cite[Theorem 7.8]{Tausk}) the weak topology on its corresponding space of finite Borel measures is induced by the Prokhorov metric~$d_{P}$ (recall expression~\eqref{eq:Prokhorov_metric}). 
\end{proof}

We now introduce the notion of unitarily equivalent RM families.
\begin{Def}\label{def:unitary_equiv}
    The families~$(X_{1},\H_{1},(\rho_{1}^{f})_{f\in C_{c}(\R)})$ and~$(X_{2},\H_{2},(\rho_{2}^{f})_{f\in C_{c}(\R)})$ are {\bf{unitarily equivalent}} if there exists a (single) unitary map~$U: \H_{1}\to\H_{2}$ such that for all~$f\in C_{c}(\R)$,
\[ \rho^{f}_{2}=\Phi_{\ast}\rho^{f}_{1} \]
with~$\Phi: \Lin(\H_{1})\to \Lin(\H_{2})$ given by~$\Phi(A):= UAU^{-1}$.
\end{Def}
If two families~$(M_{1},\H_{1},(\rho_{1}^{f})_{f\in C_{c}(\R)})$ and~$(M_{2},\H_{2},(\rho_{2}^{f})_{f\in C_{c}(\R)})$ are unitarily equivalent and induced by two closed Riemannian manifolds~$(M_{1},g_{1})$ and~$(M_{2},g_{2})$, one immediate consequence is that
\begin{align*}
    \mu_{g_{1}}(M_{1})=\mu_{g_{2}}(M_{2})
\end{align*}
by definition of the push-forward measures. Moreover, in Theorem~\ref{prop:reconstruction} we show that two RM families induced by smooth closed Riemannian manifolds are unitarily equivalent if and only if the manifolds are isometric.

The previous concepts allow us to introduce a novel notion of convergence for sequences of RM triples. Our primary interest will be on sequences that are induced by closed Riemannian manifolds. However, the limiting object need not be induced by a closed Riemannian manifold again.

We now move on to sequences of measure spaces
(as pointed out earlier, we always restrict attention to finite measures).
\begin{Def}[RM-convergence]\label{def:RM_conv}
    A sequence~$((X_{n},\H_{n},(\rho^{f}_{n})_{f\in C_{c}(\R)}))_{n\in\N}$ 
    {\bf{converges in the RM sense}} to
~$(X,\H,(\rho^{f})_{f\in C_{c}(\R)})$ if there exist unitary operators~$U_{n}: \H_{n}\to \H$ such that
\begin{align*}
    (\Phi_{n})_{\ast}\rho^{f}_{n}\to \rho^{f} \;\textrm{weakly} \qquad
    \text{for all~$f\in C_{c}(\R)$}\:.
\end{align*}
If the sequence and the limit are induced by closed Riemannian manifolds~$(M_n, g_n)$ and~$(M,g)$, respectively, then we again say
that~$((M_{n},g_{n}))_{n\in\N}$ converges in the RM sense to~$(M,g)$.
\end{Def}

\begin{Remark} \label{remvague} \rm{
 In the above definition of RM convergence it is important to consider weak convergence of the measures and not vague convergence (which is tested against continuous compactly supported functions). Indeed, if the Hilbert space~$\H$ is infinite dimensional and~$C_{0}(\F)=\{ 0 \}$ (see \cite[Theorem 3.5]{Acharyya} or \cite[Remark 3.13]{Iommi_Velozo}). In that case, any sequence of measures converges vaguely. \hfill \QEDrem
}\end{Remark}

The following remark discusses one immediate consequence of RM convergence, namely volume convergence.
\begin{Remark}\rm{
Regularized measure convergence of a sequence of RM families implies, in particular, convergence of the corresponding sequence of volumes. Indeed, integrating against constant map~$\eta: \F\to\R, \eta(A)=1$ and using weak convergence yields that
\begin{align*}
    \rho^{f}_{n}(\F_{n})=\rho^{f}_{n} \big( \Phi_{n}^{-1}(\F) \big)= \big((\Phi_{n})_{\ast}\rho^{f}_{n} \big)(\F)=\int_{\F}1\,d((\Phi_{n})_{\ast}\rho^{f}_{n})\to \int_{\F}1\,d\rho^{f}=\rho^{f}(\F) \:,
\end{align*}   
where we used that~$\Phi_{n}^{-1}(\F)=\F_{n}$ ($\Phi_{n}$ preserves rank and non-negativity). If the sequences of RM triples and the limiting RM triple are induced, respectively, by closed Riemannian manifolds~$((M_{n},g_{n}))_{n\in\N}$ and~$(M,g)$, 
one gets more concretely that
\begin{align*}
    \mu_{g_{n}}(M_{n})\to\mu_{g}(M) \:,
\end{align*}
as desired. \hfill \QEDrem
}\end{Remark}

The following lemma addresses uniqueness of RM limits.

\begin{Lemma}\label{lem:uniqueness}
    Let~$( X_{n},\H_{n},(\rho^{f}_{n})_{f\in C_{c}(\R)})$ be a sequence converging 
    in the RM sense to
    \begin{align*}
    (X,\H,(\rho^{f})_{f\in C_{c}(\R)}) \quad &\textrm{along}\quad (U_{n})_{n\in\N}\quad \textrm{with } U_{n}: \H_{n}\to \H\\
\text{and} \qquad    (Y,\Tilde{\H},(\tilde{\rho}^{f})_{f\in C_{c}(\R)}) \quad &\textrm{along}\quad (\tilde{U}_{n})_{n\in\N}\quad \textrm{with }\tilde{U}_{n}: \H_{n}\to \Tilde{\H} \:.
    \end{align*}
    Then, for every~$f\in C_{c}(\R)$ and~$\varepsilon>0$ there exists a unitary map~$V: \H\to\Tilde{\H}$ (with associated unitary conjugation~$\Phi: \Lin(\H)\to \Lin(\Tilde{\H})$) such that
\[ d_{P}(\Phi_{\ast}\rho^{f},\Tilde{\rho}^{f})<\varepsilon \]
    (where~$d_{P}$ again denotes the Prokhorov metric).
\end{Lemma}
\begin{proof}
    Let~$\Phi_{n}$ and~$\Tilde{\Phi}_{n}$ denote, respectively, unitary conjugation of~$U_{n}$ and~$\Tilde{U}_{n}$. Since unitary conjugation is an isometric bijection, it leaves the Prokhorov metric invariant. Moreover, the weak topology on the spaces of finite Borel measures on~$\F$ and~$\Tilde{\F}$ is induced by the Prokhorov metric~$d_{P}$ by Lemma~\ref{lem:metric}. Thus, by weak convergence of~$(\Phi_{n})_{\ast}\rho^{f}_{n}$ to~$\rho^{f}$ and~$(\Tilde{\Phi}_{n})_{\ast}\rho^{f}_{n}$ to~$\Tilde{\rho}^{f}$ it follows that
 
    \begin{align*}
        d_{P} \big( (\Psi_{n})_{\ast}\rho^{f},\Tilde{\rho}^{f} \big)&\leq d_{P} \big( (\Psi_{n})_{\ast}\rho^{f},(\tilde{\Phi}_{n})_{\ast}\rho^{f}_{n} \big)+d_{P} \big( (\tilde{\Phi}_{n})_{\ast}\rho^{f}_{n},\Tilde{\rho}^{f} \big)\\
        &=d_{P} \big( \rho^{f},(\Phi_{n})_{\ast}\rho^{f}_{n} \big)+d_{P} \big( (\tilde{\Phi}_{n})_{\ast}\rho^{f}_{n},\Tilde{\rho}^{f} \big) \:,
    \end{align*}
    where~$\Psi_{n}: \Lin(\H)\to \Lin(\Tilde{\H})$ with~$\Psi_{n}(A):=V_{n}AV_{n}^{-1}$ and~$V_{n}:=\tilde{U}_{n}{U}_{n}^{-1}$, and where we used that~$\tilde{\Phi}_{n}=\Psi_{n}\circ {\Phi}_{n}$. The statement now follows, given~$\varepsilon$, by choosing~$n$ sufficiently large.
\end{proof}

We finally remark that, in Theorem~\ref{theo:unique} we will establish a stronger notion of uniqueness of RM limits: if the RM limit of a sequence of RM triples is induced by a rough closed Riemannian manifold, then it is unique up to unitary equivalence (in the sense of Definition~\ref{def:unitary_equiv}).

\section{RM convergence with manifold limits} \label{secRM}
Having introduced the general setup, we now turn our attention 
to sequences of RM families induced by closed Riemannian manifolds.

\subsection{A reconstruction result and uniqueness of limits} \label{secunique} \hfill
    
    \vspace{0.2cm}

In Lemma \ref{lem:regularization_op} we established that $R^{f}$ is a linear bounded operator. In particular, this implies that also the operator $R^{f}(x): L^{2}(M,g)\to\R$ given by $R^{f}(x)v:=(R^{f}v)(x)$ for any $x\in M$ is linear and bounded, where $f\in C_{c}(\R)$. Indeed, 
\begin{align*}
     |(R^{f}v)(x)| \leq\|R^{f}v\|_{\infty}\leq\|R^{f}v\|_{C^{0,\alpha}(M)}\leq C\|v\|_{L^{2}(M,g)}
    \end{align*}
and linearity is clear. Furthermore, this yields that the operator $F^{f}: M\to\F$ is continuous for every $f\in C_{c}(\R)$. This property will be relevant in this section and the next one.

The following result provides a reconstruction theorem for RM families: if two families are unitarily equivalent (in the sense that there exists a unitary map~$U : \H_{1}\to \H_2$ such that~$\Phi_{\ast}\rho^{f}_{1}=\rho^{f}_{2}$ for all~$f\in C_{c}(\R)$) and each is induced by a smooth closed Riemannian manifold, then these manifolds are isometric. In order to prove this, we first establish that if there exists a unitary map
\[ U : \H_{1} = L^2(M_1, g_1) \to \H_2 = L^2(M_2, g_2) \]
such that for all~$f\in C_{c}(\R)$,~$\Phi_{\ast}\rho^{f}_{1}=\rho^{f}_{2}$ (with~$\Phi$ the conjugation map), then the corresponding Laplacians are isospectral and~$U$ is an \emph{order isomorphism}. This means that~$U$ is a linear bijection which satisfies that for any~$u\in \H_{1}$ the relation
    \begin{align}\label{eq:order_isomorphism}
        u\geq0\; \textrm{ a.e.} \;\;\iff\;\; Uu\geq0\;\textrm{ a.e.}
    \end{align}
In order to conclude that the two manifolds are isometric we use \cite[Theorem 1.1]{Arendt_Elst} which establishes this property provided there exists an order isomorphism~$U: \H_{1}\to \H_{2}$ satisfying that~$Ue^{-\Delta_{g_{1}}t}=e^{-\Delta_{g_{2}}t}U$ for any~$t>0$ (with~$e^{-\Delta_{g}t}$ the heat semigroup associated to the Laplacian).
\begin{Thm}\label{prop:reconstruction}
    Let~$(M_{1},g_{1})$ and~$(M_{2},g_{2})$ be continuous connected closed Riemannian manifolds which induce corresponding RM families~$(M_{1},\H_{1},(\rho^{f}_{1}))_{f\in C_{c}(\R)}$ as well as~$(M_{2},\H_{2},(\rho^{f}_{2})_{f\in C_{c}(\R)})$. Assume that the families are unitarily equivalent, i.e.\ that there exists a unitary map~$U : \H_{1}\to \H_2$ such that for all~$f\in C_{c}(\R)$
        \begin{align}\label{eq:measure_preservation}
            \Phi_{\ast}\rho^{f}_{1}=\rho^{f}_{2}, \quad \textrm{with}\quad \Phi: \Lin(\H_{1})\to \Lin(\H_{2}),\quad \Phi(A):=UAU^{-1}\;.
        \end{align}
    Then,~$\Delta_{g_{1}}$ and~$\Delta_{g_{2}}$ are isospectral and~$U$ or~$-U$ is an order isomorphism. Finally, if the metrics are smooth, then~$(M_{1},g_{1})$ and~$(M_{2},g_{2})$ are isometric if and only if the families are unitarily equivalent.
\end{Thm}
\begin{proof}
    In the first place, we will show that~$\Delta_{g_{1}}$ and~$\Delta_{g_{2}}$ are isospectral and that the corresponding spectral projection operators~$P^{(1)}_{\lambda}$ and~$P^{(2)}_{\lambda}$ for~$\lambda\in \sigma(\Delta_{g_{1}})=\sigma(\Delta_{g_{2}})$ satisfy
    the relation
    \begin{align}\label{eq:intertwined_Laplacians}
        UP^{(1)}_{\lambda}=P^{(2)}_{\lambda}U \:.
    \end{align}
    To this end, consider two arbitrary vectors~$u,v\in\H_i$ with~$i \in \{1,2\}$. Since~$\rho^{f}_{i}=(F_{i}^{f})_{\ast}\mu_{g_{i}}$, by definition of the push-forward we have
    (for the definition of the push-forward measure see~\eqref{eq:push_forward_measure} in the appendix, which we apply for~$\mu=\rho^{f}_{i}$,~$m=F^{f}_{i}$ and~$l: \Lin(\H_{i})\to\R, l(A):=(Au,v)_{\H_{i}}$)
    \begin{align}\label{eq:relation_inner_prod}
        \int_{\F_{i}} (Au,v)_{\H_{i}}\:d\rho^{f}_{i}(A)&=\int_{M_{i}}(F^{f}_{i}(x)u,v)_{\H_{i}}\:d\mu_{g_{i}}(x)=\int_{M_{i}}(R^{f}_{i}u)(x)(R^{f}_{i}v)(x)\:d\mu_{g_{i}}(x)\nonumber\\
        &=(R^{f}_{i}u,R^{f}_{i}v)_{\H_{i}}\\
        &=((R^{f}_{i})^{2}u,v)_{\H_{i}}=(f(\Delta_{g_{i}})^{2}u,v)_{\H_{i}} \:,
    \end{align}
    where we used that~$R^{f}_{i}=f(\Delta_{g_{i}})$ is selfadjoint on~$\H_{i}$. Using this expression together with the definition of the push-forward measure (see again~\eqref{eq:push_forward_measure}, now with~$\mu=\rho^{f}_{1}$,~$m=\Phi$ and~$l: \Lin(\H_{2})\to\R$ with~$l(B):=(BUu,Uv)_{\H_{2}}$) gives
    \begin{align}
        &(f(\Delta_{g_{2}})^{2}Uu,Uv)_{\H_{2}}=\int_{\F_{2}}(BUu,Uv)_{\H_{2}}d\rho^{f}_{2}(B)=\int_{\F_{1}}(\Phi(A)Uu,Uv)_{\H_{2}}d\rho^{f}_{1}(A)\nonumber\\
        &\;=\int_{\F_{1}}(UAu,Uv)_{\H_{2}}d\rho^{f}_{1}(A)=\int_{\F_{1}}(Au,v)_{\H_{1}}d\rho^{f}_{1}(A)=(f(\Delta_{g_{1}})^{2}u,v)_{\H_{1}} \:.\nonumber
    \end{align}
    Since~$u,v\in\H_{1}$ are arbitrary, this yields
    \begin{align}\label{eq:functional_calc_conjugation}
        Uf(\Delta_{g_{1}})^{2}=f(\Delta_{g_{2}})^{2}U
    \end{align}
    In particular, this relation holds for a function~$f\in C_{c}(\R)$ chosen such that~$f(\lambda_{1,k})=1$ (with~$\lambda_{1,k}$ the~$k^\text{th}$ eigenvalue of~$\Delta_{g_{1}}$ and~$k\in\N_{0}$ arbitrary) and~$f(x)=0$ for~$x\in(\sigma(\Delta_{g_{1}})\cup \sigma(\Delta_{g_{2}}))\setminus\{\lambda_{1,k}\}$. Such a function exists by discreteness of the spectra of~$\Delta_{g_{1}}$ and~$\Delta_{g_{2}}$. Moreover, expanding~$f(\Delta_{g_{1}})^{2}$ with the use of the functional calculus of~$\Delta_{g_{1}}$ and using~\eqref{eq:functional_calc_conjugation} we see that for this choice of~$f$,
\beq \label{eq:spectral_proj_conjugation}
        f^{2}(\Delta_{g_{i}})=\sum_{\lambda\in\sigma(\Delta_{g_{i}})}f^{2}(\lambda)P^{(i)}_{\lambda}=P^{(i)}_{\lambda_{1,k}}\implies UP^{(1)}_{\lambda_{1,k}}=P^{(2)}_{\lambda_{1,k}}U \:,
\eeq
    where~$P^{(i)}_{\lambda}$ denotes the spectral projection operator onto the eigenspace~$\ker{(\Delta_{g_{i}}-\lambda)}$ (and~$P^{(i)}_{\lambda}=0$ if~$\lambda\not\in\sigma(\Delta_{g_{i}})$). So,~$\lambda_{1,k}\not\in\sigma(\Delta_{g_{2}})$ if and only if~$P^{(2)}_{\lambda_{1,k}}=0$. Nevertheless, by expression~\eqref{eq:spectral_proj_conjugation},~$U^{-1} P^{(2)}_{\lambda_{1,k}}U\neq0$, so~$\lambda_{1,k}\in \sigma(\Delta_{g_{2}})$ and so~$\sigma(\Delta_{g_{1}})\subset\sigma(\Delta_{g_{2}})$. Moreover,~\eqref{eq:spectral_proj_conjugation} implies that~$P^{(1)}_{\lambda_{1,k}}$ and~$P^{(2)}_{\lambda_{1,k}}$ have the same rank (so~$\lambda_{1,k}$ has the same multiplicity in~$\sigma(\Delta_{g_{1}})$ and~$\sigma(\Delta_{g_{2}})$). Reversing the role of the metrics, we obtain that
\[ \sigma(\Delta_{g_{1}})=\sigma({\Delta_{g_{2}}}) \:, \]
with the same multiplicities.
    In the following we denote by~$\lambda_{k}:=\lambda_{1,k}=\lambda_{2,k}$. 
  
    Secondly, we prove that~$U$ or~$-U$ is an order isomorphism. We begin by noting that~$U$ maps the eigenspace~$\ker(\Delta_{g_{1}})$ onto~$\ker(\Delta_{g_{2}})$. Let~$(\varphi_{i,n})_{n\in\N}$ be an orthonormal basis of~$\H_{i}$ consisting of eigenvectors of~$\Delta_{g_{i}}$,~$N\in\N$ arbitrary and~$u^{N}\in\textrm{span}\{\varphi_{1,n}: 0\leq n\leq N-1\}\subset \H_{1}$. From the Dirichlet energy~\eqref{eq:Dirichlet_energy} it readily follows that the eigenvectors of~$\Delta_{g_{i}}$ associated to~$\lambda_{0}=0$ must be constant for connected manifolds. The (normalized) eigenvector is the function~$\varphi_{i,0}=(\mu_{g_{1}}(M_{1}))^{-1/2}=(\mu_{g_{2}}(M_{2}))^{-1/2}$ (equality follows from~\eqref{eq:measure_preservation}, which implies that~$\rho^{f}_{1}(\F_{1})=\rho^{f}_{2}(\F_{2})$). Let~$\tilde{\varphi}_{i,0}:=(\mu_{g_{i}}(M_{i}))^{1/2}\varphi_{i,0}=1$ for~$i\in\{1,2\}$. By~\eqref{eq:functional_calc_conjugation} we have that~$UP^{(1)}_{0}=P^{(2)}_{0}U$ and thus~$P^{(2)}_{0}U\tilde{\varphi}_{1,0}=UP^{(1)}_{0}\tilde{\varphi}_{1,0}=U\tilde{\varphi}_{1,0}$. So,~$U\tilde{\varphi}_{1,0}\in \ker\{\Delta_{g_{2}}\}$ and there exists a constant~$c\in \R$ such that~$U\tilde{\varphi}_{1,0}=c\tilde{\varphi}_{2,0}$. Since~$U$ is a unitary map,
    \begin{align*}
        \mu_{g_{1}}(M_{1})=\|\tilde{\varphi}_{1,0}\|^{2}_{\H_{1}}=\|U\tilde{\varphi}_{1,0}\|^{2}_{\H_{2}}=c^{2} \mu_{g_{2}}(M_{2})\implies c=\pm1
    \end{align*}
    where we used that~$\mu_{g_{1}}(M_{1})=\mu_{g_{2}}(M_{2})$. So,~$U\tilde{\varphi}_{1,0}=\pm \tilde{\varphi}_{2,0}$, and we can assume without loss of generality that~$U\tilde{\varphi}_{1,0}=\tilde{\varphi}_{2,0}$ (otherwise replace~$U$ by~$-U$; this leaves~$\Phi$ unchanged). Note that even if the volumes of the manifolds were different (so we would have that~$U\tilde{\varphi}_{1,0}=\pm a \tilde{\varphi}_{2,0}$ with~$a>0$), the following argument would still go through. 

Having fixed the sign of~$U$, the main argument which allows us to conclude that~$U$ is an order isomorphism is that the local correlation operators~$F^{f}_{i}$ encode signs.
This can be shown as follows (for a detailed discussion see Remark~\ref{rem:Uorderiso}). Consider a function~$f\in C_{c}(\R)$ with~$f(\lambda_{n})=1$ for~$n\leq N-1$. 
We choose a vector
\[ u^{N}\in \textrm{span}\{\varphi_{1,n}: 0\leq n\leq N-1\} \:. \]
Then, by the spectral decomposition of~$R^{f}_{i}=f(\Delta_{g_{i}})$
and using that~$P^{(2)}_{\lambda}U=UP^{(1)}_{\lambda}$, 
 it follows that
\[ R^{f}_{1}u^{N}=u^{N},\; R^{f}_{2}(Uu^{N})=Uu^{N} \quad \text{and} \quad
R^{f}_{i}\tilde{\varphi}_{i,0}=\tilde{\varphi}_{i,0} \]
(where~$\tilde{\varphi}_{i,0}$ is again the constant function one). Thus
    \begin{align}
        \big( F^{f}_{1}(x)\tilde{\varphi}_{1,0},u^{N} \big)_{\H_{1}} &= \big( (R^{f}_{1}\tilde{\varphi}_{1,0})(x),(R^{f}_{1}u^{N})(x) \big)_{\R}=u^{N}(x)\label{eq:F_relations1}\\
        \big( F^{f}_{2}(y)\tilde{\varphi}_{2,0},Uu^{N} \big)_{\H_{2}} &= \big( Uu^{N} \big)(y)\label{eq:F_relations2}\\
        \big( \Phi(A)\tilde{\varphi}_{2,0},Uu^{N} \big)_{\H_{2}} &= \big( A\tilde{\varphi}_{1,0},u^{N} \big)_{\H_{1}} \:, \label{eq:F_relations3}
    \end{align}
    where~$x\in M_{1}$, $y\in M_{2}$ and~$A\in \F_{1}$.

    For a vector~$v\in\H_{i}$, consider~$v_{\min}:=\min{\{0,v\}}$. We now show that for any vector~$u^{N}$ we have that~$(Uu^{N})_{\min}=0$ if and only if~$u^{N}_{\min}=0$. Using expressions~\eqref{eq:F_relations1}-\eqref{eq:F_relations3} together with the
    definition of the push-forward measure, we see that
    \begin{align*}
&        \big\| (Uu^{N})_{\min} \big\|_{\H_{2}}^{2}=\int_{M_{2}} \big( (Uu^{N})_{\min}(y) \big)^{2}\:d\mu_{g_{2}}(y) \\
&=\int_{M_{2}}\big((F^{f}_{2}(y)\tilde{\varphi}_{2,0},Uu^{N})_{\H_{2}}\big)_{\min}^{2}d\mu_{g_{2}}(y)\\
        &=\int_{\F_{2}}\big(B\tilde{\varphi}_{2,0},Uu^{N})_{\H_{2}}\big)_{\min}^{2}d\rho^{f}_{2}(B)=\int_{\F_{1}}\big(UAU^{-1}\tilde{\varphi}_{2,0},Uu^{N})_{\H_{2}}\big)_{\min}^{2}d\rho^{f}_{1}(A)\\
        &=\int_{\F_{1}}\big(A\tilde{\varphi}_{1,0},u^{N})_{\H_{1}}\big)_{\min}^{2}d\rho^{f}_{1}(A)=\int_{M_{1}}\big((F^{f}_{1}(x)\tilde{\varphi}_{1,0},u^{N})_{\H_{1}}\big)_{\min}^{2}d\mu_{g_{1}}(x)\\
        &=\int_{M_{1}}u^{N}_{\min}(y)^{2}d\mu_{g_{1}}(y)= \big\| u^{N}_{\min} \big\|_{\H_{1}}^{2} \:.
    \end{align*} 
    Recall that~$u^{N}$ consists of linear combinations of a finite number of basis vectors of~$\H_{1}$. Since finite linear combinations of basis vectors are dense in~$\H_{1}$ (cf.\ \cite[Corollary 5.10]{Brezis}), for any~$u\in \H_{1}$, there exists a sequence~$(u^{N})_{N\in\N}$ such that~$u^{N}\to u$ in~$\H_{1}$ (moreover,~$\|u_{\min}-u^{N}_{\min}\|_{\H_{1}}\leq\|u-u^{N}\|_{\H_{1}}\to0$). By unitarity, also~$Uu^{N}\to Uu$ in~$\H_{2}$ and we conclude that~$\|u_{\min}\|_{\H_{1}}=\|(Uu)_{\min}\|_{\H_{2}}$ for arbitrary~$u\in\H_{1}$. Therefore,~$U$ satisfies expression~\eqref{eq:order_isomorphism} and, since it is linear and bijective, it follows that it is an order isomorphism.

    Finally, as the spectral projection operators are related by~$P^{(1)}_{\lambda}=U^{-1} P^{(2)}_{\lambda}U$, performing a spectral decomposition of the heat semi-groups~$e^{-\Delta_{g_{i}}t}$ (with~$t>0$) yields
    \begin{align}\label{eq:heat_intertwined}
        e^{-\Delta_{g_{1}}t}u=\sum_{\lambda\in \sigma}e^{-\lambda t}P^{(1)}_{\lambda}u=\sum_{\lambda\in \sigma}e^{-\lambda t}U^{-1}P^{(2)}_{\lambda}Uu \;\;\;\implies
        \;\;\; Ue^{-\Delta_{g_{1}}t}=e^{-\Delta_{g_{2}}t}U \:,
    \end{align}
    where~$\sigma:=\sigma(\Delta_{g_{1}})=\sigma(\Delta_{g_{2}})$ and~$u\in\H_{1}$. Since, in addition,~$U$ is an order isomorphism, if the metrics are smooth, \cite[Theorem 1.1]{Arendt_Elst} implies existence of an isometry from~$(M_{1},g_{1})$ to~$(M_{2},g_{2})$.

In order to prove the converse statement, let~$\psi : M_{1}\to M_{2}$ be an isometry. Invariance of the Laplacian under isometries (i.e.~$\Delta_{g_{2}}(u\circ\psi^{-1})=(\Delta_{g_{1}}u)\circ\psi^{-1}$ for any~$u\in D(\Delta_{g_{1}})$) implies that
    \begin{align*}
        F^{f}_{2}(\psi(x))=UF^{f}_{1}(x)U^{-1}
    \end{align*}
    where~$U:\H_{1}\to \H_{2}$ with~$Uu:=u\circ \psi^{-1}$ is unitary and~$\mu_{g_{2}}=\psi_{\ast}\mu_{g_{1}}$. Therefore, for any~$f\in C_{c}(\R)$ we find
    \begin{align*}
        \rho^{f}_{2}=(F^{f}_{2})_{\ast}\mu_{g_{2}}=(F^{f}_{2}\circ \psi)_{\ast}\mu_{g_{1}}=(\Phi\circ F^{f}_{1})_{\ast}\mu_{g_{1}}=\Phi_{\ast}\rho^{f}_{1}\:,
    \end{align*}
    where~$\Phi:\Lin(\H_{1})\to \Lin(\H_{2})$ with~$\Phi(A):=UAU^{-1}$.
\end{proof}
\begin{Remark}\label{rem:Uorderiso}\rm{
  We emphasize that the crucial ingredients that allow us to conclude that~$U$ is an order isomorphism are that the local correlation operators encode the signs of the functions in spectral subspaces (in the sense of expressions~\eqref{eq:F_relations1}-\eqref{eq:F_relations3}) together with preservation of the correlation measures~$\rho^{f}_{i}$ (in the sense of expression~\eqref{eq:measure_preservation}). By comparison, 
  the fact that~$U$ maps the eigenspace~$\ker(\Delta_{g_{1}})$ onto~$\ker(\Delta_{g_{2}})$ relies on the relation~\eqref{eq:intertwined_Laplacians} as well as the isospectrality of~$M_{1}$ and~$M_{2}$ (for general isospectral manifolds such a unitary map is known to exist, see page 5 in \cite{drums}).
  
The sense in which the operators~$F^{f}_{i}$ (for a suitable cut-off function~$f$) encode the signs of functions becomes clearer through the following argument. Let~$u^{N}, \tilde{\varphi}_{1,0}, \tilde{\varphi}_{2,0}$ and the function~$f$ be as in the above proof and consider
the following sets
    \begin{align*}
        &\Omega_{1}:=\{A\in\F_{1}: (A\tilde{\varphi}_{1,0},u^{N})_{\H_{1}}<0\} \\
        &\Omega_{2}:=\{B\in\F_{2}: (B\tilde{\varphi}_{2,0},Uu^{N})_{\H_{2}}<0\} \:.
    \end{align*}
    Note that~\eqref{eq:F_relations1}-\eqref{eq:F_relations3} allow us to conclude that 
    \begin{align*}
        &(F^{f}_{1})^{-1}(\Omega_{1})=\{x\in M_{1}:u^{N}(x)<0\}\\
        &(F^{f}_{2})^{-1}(\Omega_{2})=\{y\in M_{2}:(Uu^{N})(y)<0\}\\
        &\Phi^{-1}(\Omega_{2})=\Omega_{1} \:.
    \end{align*}
    Therefore,
    \begin{align*}
        \mu_{g_{2}} \big( \{y\in M_{2}:(Uu^{N})(y)<0\} \big)=\rho^{f}_{2}(\Omega_{2})=\rho^{f}_{1}(\Omega_{1})=\mu_{g_{1}} \big( \{x\in M_{1}: u^{N}(x)<0\} \big) \:,
    \end{align*}
    where in the first equality we used that~$\rho^{f}_{2}= (F^{f}_{2})_{\ast}\mu_{g_{2}}$, in the second that~$\rho^{f}_{2}= (\Phi)_{\ast}\rho^{f}_{1}$ and in the third that~$\rho^{f}_{1}= (F^{f}_{1})_{\ast}\mu_{g_{1}}$. \hfill \QEDrem
}  
\end{Remark}

\begin{Remark} {\rm{ As a potential generalization of our results,
we remark that Theorem~5.8 in \cite{Lenz_et_al} might make it possible to extend the isometry conclusion of the previous reconstruction result (Theorem~\ref{prop:reconstruction}) to manifolds with {\em{continuous metrics}} (instead of smooth). This result states that if~$U$ is an order isomorphism intertwining~$F_{g_{1}}$ and~$F_{g_{2}}$, and they are are strictly local regular irreducible Dirichlet forms satisfying the Sobolev-to-Lipschitz condition (for the relevant definitions see the cited paper), then the manifolds are isometric with respect to their intrinsic distance~$d_{F_{g_{i}}}$. Note that, for a continuous metric~$g$, the associated Dirichlet energy~$F_{g}$ is a strongly local regular Dirichlet form (see \cite[page 636]{Kuwae_Shioya}) and, by \cite[Corollary 4.27]{Mondino_Ryborz}, it satisfies the Sobolev-to-Lipschitz property. It would remain to show that this Dirichlet form is an irreducible form and to identify the intrinsic distance~$d_{F_{g_{i}}}$ with the Riemannian distance~$d_{g_{i}}$. Since the manifold is closed,~$(M,d_{g_{i}})$ is complete, and strict locality would follow. Then, Corollary 2.5 in \cite{Lenz_et_al} and the previously established intertwining of the heat semi-groups~\eqref{eq:heat_intertwined} imply that~$U$ intertwines the Dirichlet forms. Consequently, \cite[Theorem 5.8]{Lenz_et_al} would yield that~$(M_{1},d_{g_{1}})$ and~$(M_{2},d_{g_{2}})$ are isometric. }} \hfill \QEDrem

\end{Remark}

In the following theorem we establish uniqueness of RM limits up to unitary equivalence (in the sense of Definition~\ref{def:unitary_equiv})m provided these limits are induced by rough closed Riemannian manifolds.

\begin{Thm}\label{theo:unique}
    Let~$(  M_{n},\H_{n},(\rho^{f}_{n})_{f\in C_{c}(\R)})$ be a sequence converging in the RM sense to the triples 
    \begin{align*}
    (M,\H_{M},(\rho_{M}^{f})_{f\in C_{c}(\R)}) \quad &\textrm{along}\quad (U_{M,n})_{n\in\N}\quad \textrm{with }U_{M,n}: \H_{n}\to \H_{M}\\
    (N,\H_{N},(\rho_{N}^{f})_{f\in C_{c}(\R)}) \quad &\textrm{along}\quad (U_{N,n})_{n\in\N}\quad \textrm{with }U_{N,n}: \H_{n}\to \H_{N} \:,
    \end{align*}
    induced, respectively, by rough closed Riemannian manifolds~$(M,g_{M})$ and~$(N,g_{N})$. Then there exists a (single) unitary map~$V:\H_{M}\to\H_{N}$ such that for every~$f\in C_{c}(\R)$ it holds that
\begin{align*}
    \rho^{f}_{N}=\Phi_{\ast}\rho^{f}_{M}, \quad \textrm{with}\quad \Phi(A)=VAV^{-1}
\end{align*}
    In particular, if the metrics are smooth, then the manifolds~$M$ and~$N$ are isometric.
\end{Thm}
\begin{proof}
    Consider the sequence~$(M_{n},\H_{n},(\rho_{n}^{f})_{f\in C_{c}(\R)})$ induced by~$(M_{n},g_{n})$ and two sequences of unitary maps~$(U_{M,n})_{n\in\N}$ and~$(U_{N,n})_{n\in\N}$, with~$U_{M,n}: \H_{n}\to \H_{M}$ and~$U_{N,n}: \H_{n}\to \H_{N}$, such that, for all~$f \in C_c(\R)$,
    \begin{align*}
        &(\Phi_{M,n})_{\ast}\rho^{f}_{n}\rightharpoonup \rho^{f}_{M}\quad\textrm{with}\quad \Phi_{M,n}:\Lin(\H_{n})\to \Lin(\H_{M}),\quad\Phi_{M,n}(A):=U_{M,n}AU_{M,n}^{-1}\\
        &(\Phi_{N,n})_{\ast}\rho^{f}_{n}\rightharpoonup \rho^{f}_{N}\;\quad\textrm{with}\quad\Phi_{N,n}:\Lin(\H_{n})\to \Lin(\H_{N}),\quad\;\Phi_{N,n}(A):=U_{N,n}AU_{N,n}^{-1} \:.
    \end{align*}
    Moreover, for a function~$f\in C_{c}(\R)$ we use the notations
\begin{align*}
 R^{f}_{M} &:=f(\Delta_{g_{M}}), &\hspace*{-1cm} R^{f}_{N}&:=f(\Delta_{g_{N}})  \\
 F^{f}_{M}(x) &:=(R^{f}_{M}(x))^{\ast}R^{f}_{M}(x)\:, &\hspace*{-1cm}
F^{f}_{N}(y)&:=(R^{f}_{N}(y))^{\ast}R^{f}_{N}(y) \:,
\end{align*}
where~$x\in M$ and~$y\in N$.

    The proof proceeds in three steps: \\[0.3em]
    \textbf{Step 1:} Consider the sequence of unitary maps~$(V_{n})_{n\in \N}$ given by
    \begin{align*}
        V_{n}:\H_{M}\to \H_{N},\quad  V_{n}  :=U_{N,n} \,U_{M,n}^{-1}
    \end{align*}
    with associated conjugation maps~$\Psi_{n}: \Lin(\H_{M})\to \Lin(\H_{N}), \Psi_{n}(A):=V_{n}AV_{n}^{-1}$. Note that~$\Psi_{n}\circ \Phi_{M,n}=\Phi_{N,n}$. Then,
    \begin{align}\label{eq:equality_push_forwards}
        (\Psi_{n} \circ \Phi_{M,n})_{\ast}\rho^{f}_{n} =(\Phi_{N,n})_{\ast}\rho^{f}_{n}
    \end{align}

\vspace*{0.3em}

\noindent \textbf{Step 2:} In this step, we establish existence of a subsequence with~$V_{n_{l}}u\to Vu$ strongly in~$\H_{N}$ for any~$u\in\H_{M}$ and~$V: \H_{M}\to\H_{N}$ unitary, and strong convergence~$\Psi_{n_{l}}(A)\to\Psi(A)$ for any~$A\in \F_{M}$ (with~$\Psi$ the conjugation operator associated to~$V$).\\[0.3em]
    \textbf{Step 2.1:} Given a normalized eigenvector~$u_{j}$ of~$\Delta_{g_{M}}$ we decompose~$V_{n}u_{j}$ as follows:
    \begin{align}\label{eq:decomposition}
        V_{n}u_{j}=P_{N}V_{n}u_{j}+(1-P_{N})V_{n}u_{j}
    \end{align}
    where~$P_{N}$ is the orthogonal projection operator onto~$E_{N}:=\textrm{ran}(f(\Delta_{g_{N}}))\subset \H_{N}$ with~$f\in C_{c}(\R)$ a function satisfying that~$f(\lambda_{j})=1$ ($\lambda_{j}$ is the eigenvalue associated to~$u_{j}$).\\[0.3em]
    \textbf{Step 2.2:} Under the assumption that~$\|(1-P_{N})V_{n}u_{j}\|_{\H_{N}}\to0$, we establish existence of a subsequence with~$V_{n_{l}}u_{j}\to v_{j}$ strongly in~$\H_{N}$, with~$v_{j\in\H_{N}}$.

    By assumption, the second term of~\eqref{eq:decomposition} vanishes as~$n\to\infty$ strongly in~$\H_{N}$. On the other hand, the first term of~\eqref{eq:decomposition} is bounded (since~$\|P_{N}V_{n}u_{j}\|_{\H_{N}}\leq \|V_{n}u_{j}\|_{\H_{N}}=\|u_{j}\|_{\H_{M}}=1$). Boundedness in a finite-dimensional subspace of~$\H_{N}$ ($P_{N}$ projects onto~$E_{N}$, which is finite dimensional as~$f$ has compact support) implies, by Heine-Borel, that the sequence~$(V_{n}u_{j})_{n\in\N}$ is relatively compact (in the norm topology) and thus there exists a subsequence and a vector~$v_{j}\in \H_{N}$ such that
    \begin{align*}
        V_{n_{l}}u_{j}\to v_{j} \:.
    \end{align*}

\vspace*{0.3em}
    
\noindent    \textbf{Step 2.3:} We prove that~$\|(1-P_{N})V_{n}u_{j}\|_{\H_{N}}\to0$ using weak convergence of the sequences of measures.\\[0.3em]
    \textbf{Step 2.3.1:} Our next goal is to construct a test function~$q : \F_{N}\to \R$
    which is Lipschitz continuous and satisfies the relation~$q\circ F^{f}_{N}=0$. To this end, 
    given a constant~$c>0$, we choose the function~$q$ as
    \begin{align}\label{eq:q_function}
        q(B):=\min\{c,\|(1-P_{N})B\|_{\Lin(\H_{N})}\} \:,
    \end{align}
    where~$(1-P_{N})$ projects onto~$(E_{N})^{\perp}$. This function is Lipschitz continuous because, for any~$B,C\in\F_{N}$,
    \begin{align*}
        |q(B)-q(C)|&\leq \big| \| (1-P_{N})B\|_{\Lin(\H_{N})}-\| (1-P_{N})C\|_{\Lin(\H_{N})} \big| \\
        &\leq \big\| (1-P_{N})(B-C) \big\|_{\Lin(\H_{N})}\leq \|B-C\|_{\Lin(\H_{N})} \:,
    \end{align*}
    where in the first line we used that the mapping~$t\mapsto\textrm{min}\{c,t\}$ is Lipschitz continuous (with Lipschitz constant one) on~$[0,\infty)$, and we used that~$\|1-P_{N}\|_{\Lin(\H_{N})}\leq 1$.
    
    The function~$q$ defined by~\eqref{eq:q_function} has the
    desired property that~$q(F^{f}_{N}(y))=0$ for all~$y\in N$ (since~$\textrm{ran}(F^{f}_{N}(y))\subset E_{N}$), i.e.~$q$ vanishes on the support of~$\rho^{f}_{N}$. \\[0.3em] 
    \textbf{Step 2.3.2}: Using weak convergence, we show that, for any~$A\in \textrm{supp}(\rho^{f}_{M})$,
    \begin{align}\label{eq:q_conv}
        q \big( \Psi_{n}(A) \big) \to0 \:.
    \end{align}
    Weak convergence of~$(\Phi_{N,n})_{\ast}\rho^{f}_{n}$ to~$ \rho^{f}_{N}$ tested against~$q$ together with~\eqref{eq:equality_push_forwards} yield
    \begin{align}
    \int_{\F_{M}} q\circ \Psi_{n}\: d((\Phi_{M,n})_{\ast}\rho^{f}_{n}) &=\int_{\F_{N}}    \!\!q \:d((\Phi_{N,n})_{\ast}\rho^{f}_{n})\notag \\
    &\to \int_{\F_{N}} q \:d\rho^{f}_{N} =\int_{N} q\circ F^{f}_N\:d\mu_{g_{N}}=0 \:. \label{eq:integral_conv}
    \end{align}
In order to prove the claim, let us assume conversely that, along a subsequence, $q(\Psi_{n_{k}}(A)) \geq \varepsilon$ for all~$n_{k}\in \N$ and some~$\varepsilon>0$. Since~$q\circ \Psi_{n}$ is Lipschitz continuous with constant one (so is~$q$ and~$\Psi_{n}$ is an isometry), it follows that, for any operator~$B$ in the open ball~$B_{\varepsilon/2}(A)$,
    \begin{align*}
        |q(\Psi_{n_{k}}(B))-q(\Psi_{n_{k}}(A))|\leq \|\Psi_{n_{k}}(B)-\Psi_{n_{k}}(A)\|_{\Lin(\H_{N})} \leq \|B-A\|_{\Lin(\H_{M})}\leq \frac{\varepsilon}{2}
    \end{align*}
    and so~$q(\Psi_{n_{k}}(B))\geq \varepsilon/2$. Thus,
    \begin{align*}
        \int_{\F_{M}}    q(\Psi_{n_{k}}(B)) \:d \big( (\Phi_{M,n_{k}})_{\ast}\rho^{f}_{n_{k}}
        \big)(B)\geq \frac{\varepsilon}{2}\: \big((\Phi_{M,n_{k}})_{\ast}\rho^{f}_{n_{k}} \big)(B_{\varepsilon/2}(A))\:.
    \end{align*}
    Since~$(\Phi_{M,n_{k}})_{\ast}\rho^{f}_{n_{k}}$ converges weakly to~$\rho^{f}_{M}$, we conclude that (see \cite[Corollary 8.2.10]{Bogachev} for the~$\liminf$ characterization of weak convergence)
    \begin{align*}
        \liminf_{n_{k}\to\infty} \big( (\Phi_{M,n_{k}})_{\ast}\rho^{f}_{n_{k}} \big)
        \big( B_{\varepsilon/2}(A) \big)\geq \rho^{f}_{M} \big( B_{\varepsilon/2}(A) \big)>0 \:.
    \end{align*}
    which contradicts~\eqref{eq:integral_conv} and thus proves~\eqref{eq:q_conv}. \\[0.3em]
    \textbf{Step 2.3.3:} We now prove that~$\|(1-P_{N})V_{n}u_{j}\|_{\H_{N}}\to0$.
    
    By definition of~$q$, from the previous step we can conclude (this is why demanded that~$c$ is positive) that for all~$A\in\textrm{supp}(\rho^{f}_{M})$,
\[ \|(1-P_{N})\Psi_{n}(A)\|_{\Lin(\H_{N})}\to0 \:. \]
    Since this sequence is bounded by~$\|A\|_{\Lin(\H_{M})}$ (because~$\|\Psi_{n}(A)\|_{\Lin(\H_{N})}=\|A\|_{\Lin(\H_{M})}$ and~$\|1-P_{N}\|_{\Lin(\H_{N})}\leq1$) and~$F^{f}_{M}(M)$ is compact ($F^{f}_{M}$ is continuous and~$M$ is closed), Lebesgue's theorem of dominated convergence implies that
    \begin{align}\label{eq:norm_conv}
        \int_{\F_{M}}\|(1-P_{N})\Psi_{n}(A)\|_{\Lin(\H_{N})}\:d\rho^{f}_{M}(A)\to0 \:.
    \end{align}
    Let~$Q:=1-P_{N}$ (which is self-adjoint, because it is a projection operator). Using self-adjointness of~$R^{f}_{M}:=f(\Delta_{g_{M}})$ and~$Q$, unitarity of~$V_{n}$ and that~$R^{f}_{M}u_{j}=u_{j}$ (recall that~$f(\lambda_{j})=1$), we see that for an arbitrary unit vector~$v\in \H_{N}$,
        \begin{align*}
&        |(QV_{n}u_{j},v)_{\H_{N}}|=|(u_{j},V_{n}^{-1}Qv)_{\H_{M}}|=|(R ^{f}_{M}u_{j},R^{f}_{M}V_{n}^{-1}Qv)_{\H_{M}}|\\
        &=\Big|\int_{\F_{M}}(Au_{j},V_{n}^{-1}Qv)_{\H_{M}} \:d\rho^{f}_{M}(A)\Big|=\Big|\int_{\F_{M}}(Q\Psi_{n}(A)V_{n}u_{j},v)_{\H_{N}} \:d\rho^{f}_{M}(A)\Big|\\
        &\leq\int_{\F_{M}}\|Q\Psi_{n}(A)\|_{\Lin(\H_{N})} \:d\rho^{f}_{M}(A) \:,
    \end{align*}
    where in the second line we used expression~\eqref{eq:relation_inner_prod}, and in the last line the Cauchy-Schwarz inequality together with~$\|V_{n}u_{j}\|_{\H_{N}}=1$. Using expression~\eqref{eq:norm_conv}, this directly implies that
    \begin{align*}
        \|QV_{n}u_{j}\|_{\H_{N}}=\sup_{\substack{v\in \H_{N}\\ \|v\|_{\H_{N}}=1}}|(QV_{n}u_{j},v)_{\H_{N}}|\leq \int_{\F_{M}}\|Q\Psi_{n}(A)\|_{\Lin(\H_{N})}d\rho^{f}_{M}(A)\to0 \:.
    \end{align*}

\vspace*{0.3em}
    
\noindent    \textbf{Step 2.3.4:} We finally show that there exists a subsequence of unitary operators such that~$V_{n}u\to Vu$ strongly for any~$u\in\H_{M}$ with~$V: \H_{M}\to \H_{N}$ unitary (and associated conjugation map~$\Psi$) and that~$\Psi_{n_{l}}(A)\to\Psi(A)$ strongly for any~$A\in\F_{M}$.

    Repeating the argument of Steps~2.1-2.3 for each normalized eigenvector of~$\Delta_{g_{M}}$ and for the sequence of operators~$(V_{n}^{-1})_{n\in\N}$ (choosing an eigenbasis~$(w_{j})_{j\in \N}$ of~$\H_{N}$), and extracting a common subsequence we conclude that for any~$j\in\N$ 
    \begin{align*}
        V_{n_{l}}u_{j}\to Vu_{j},\quad V_{n_{l}}^{-1}w_{j}\to V'w_{j}
    \end{align*}
    with~$V:\H_{M}\to\H_{N}$ and~$V':\H_{N}\to\H_{M}$. Moreover, the same  holds for finite linear combinations of such basis vectors and, by density, for any vector~$u\in\H_{M}$ and~$v\in\H_{N}$.

    In particular, for any~$u\in \H_{M}$
    \begin{align}\label{eq:unitary_limit}
    \|Vu\|_{\H_{N}}=\lim_{n_{l}\to\infty}\|V_{n_{l}}u\|_{\H_{N}}= \|u\|_{\H_{M}} \:,
    \end{align}
    and an analogous statement holds for~$V'$. The operators~$V$ and~$V'$ are inverses of each other (this follows from the relations~$V_{n_l}V_{n_l}^{-1}=1$, $V_{n_{l}}^{-1}V_{n_{l}}=1$ and passing to the limit). Moreover, using~\eqref{eq:unitary_limit}, we conclude that
    they are unitary maps. The associated conjugation map is 
    \begin{align*}
        \Psi: \Lin(\H_{M})\to \Lin(\H_{N}),\quad\Psi(A):=VAV^{-1}
    \end{align*}
    It remains to show that~$\Psi_{n_{l}}(A)\to\Psi(A)$ in the operator norm on~$\Lin(\H_{N})$ for any~$A\in\F_{M}$. Indeed, since the operators in~$\F_{M}$ are positive semi-definite and have rank at most one, there exists a vector~$a\in\H_{M}$ such that~$Av=a(a,v)_{\H_{M}}$ for any~$v\in \H_{M}$. Thus,
    \begin{align*}
        \|\Psi_{n_{l}}(A)- \Psi(A)\|_{\Lin(\H_{N})}\leq 2\|a\|_{\H_{M}}\|V_{n_{l}}a-Va\|_{\H_{N}}\to0 \:.
    \end{align*}
    
\vspace*{0.3em}
    
\noindent    \textbf{Step 3:} We now conclude that the limiting RM triples are unitarily equivalent and that~$(M,g_{M})$ and~$(N,g_{N})$ are isometric (if the metrics are smooth).

    In the proof of Lemma~\ref{lem:uniqueness} we established that 
    \begin{align*}
        (\Psi_{n})_{\ast}\rho^{f}_{M}\to \rho^{f}_{N} \:.
    \end{align*}
    Let~$f\in C_{c}(\R)$ be arbitrary and~$\eta: \F_{N}\to \R$ be a bounded Lipschitz function. By continuity,~$\eta(\Psi_{n_{l}}(A))\to \eta(\Psi(A))$ and, using Lebesgue's dominated convergence theorem (noting that~$|\eta(\Psi(A))|\leq \|\eta\|_{\infty}$), we conclude that
    \begin{align*}
        \int_{\F_{N}}\eta(A)d\rho^{f}_{N}= \lim_{l\to\infty}\int_{\F_{N}}\eta(A)d((\Psi_{n_{l}})_{\ast}\rho^{f}_{M})= \int_{\F_{M}}\eta(\Psi(A))d\rho^{f}_{M}=\int_{\F_{N}}\eta(A)d(\Psi_{\ast}\rho^{f}_{M}) \:.
    \end{align*}

This means that~$\rho^{f}_{N}=\Psi_{\ast}\rho^{f}_{M}$ for any~$f\in C_{c}(\R)$, with~$\Psi$ the conjugation map associated to the unitary operator~$V: \H_{M}\to\H_{N}$. Finally, if the manifolds are smooth, then Theorem~\ref{prop:reconstruction}, implies that~$(M,g_{M})$ and~$(N,g_{N})$ are isometric.
\end{proof}

\subsection{Sufficient conditions for convergence}\label{sec:compact_setting}\hfill
    \vspace{0.2cm}

The goal of this section is to prove that convergence in measure with uniform roughness implies regularized measure convergence. Our main results are Theorem~\ref{theo:C0conv_RMconv} and Corollary~\ref{cor:C0conv_RMconv}:.

In this section, we will always assume that the family~$(M,\H,(\rho^{f})_{f\in C_{c}(\R)})$ is induced from a rough closed Riemannian manifold~$(M,g)$, i.e.\
\[ \H=L^{2}(M,g), \quad R^{f}:=f(\Delta_{g}),\quad F^{f}(x)=(R^{f}(x))^{\ast}R^{f}(x),\quad \rho^{f}=(F^{f})_{\ast}\mu_{g} \:, \]
where~$f\in C_{c}(\R)$. We also assume that the sequence~$((M_{n},\H_{n},(\rho^{f}_{n})_{f\in C_{c}(\R)}))_{n\in\N}$ is induced by~$((M_{n},g_{n}))_{n\in\N}$. Moreover, we assume that for each~$n\in\N$, there exists a diffeomorphism~$\varphi_{n}: M_{n}\to M$ and consider the metric~$\tilde{g}_{n}:=(\varphi_{n})_{\ast}g_{n}$ on~$M$. We choose the unitary operator obtained by pointwise multiplication
\begin{align}\label{eq:unitary_map}
        U_{n}:\H_{n}\to\H, \quad \textrm{with } (U_{n}u)(x):=w_{n}(x)\: u(\varphi_{n}^{-1}(x)) \quad \!\textrm{and}\quad w_{n}:=\Big(\frac{{\det\tilde{g}_{n}}}{{\det g}}\Big)^{1/4}
\end{align}
where~$x\in M$ (if~$M_{n}=M$ we fix~$\varphi_{n}$ to be the identity). Secondly, we introduce the operator~$\widehat{F}^{f}_{n}:=\Phi_{n}\circ F^{f}_{n}: M_{n}\to \Lin(\H)$, which at every~$x\in M_{n}$ is given by 
\[ \widehat{F}^{f}_{n}(x)=U_{n}\,F^{f}_{n}(x)\,U_{n}^{-1}\;. \]
where~$F^{f}_{n}:M_{n}\to \Lin(\H_{n})$ and~$\Phi_{n}: \Lin(\H_{n})\to \Lin(\H)$ is again
the operator of conjugation by~$U_n$. In particular,
\begin{align}\label{eq:alternative_RMC}
    (\widehat{F}^{f}_{n})_{\ast}\mu_{g_{n}}=(\Phi_{n})_{\ast}(F^{f}_{n})_{\ast}\mu_{g_{n}}=(\Phi_{n})_{\ast}\rho^{f}_{n} \:.
\end{align}
Note that the measure on the right hand side lies at the core of the notion of regularized measure convergence introduced in Definition~\ref{def:RM_conv}. 

For the following constructions, it will be useful to introduce the notion
that a {\em{sequence of operator-valued functions}}~$(A_{n})_{n\in\N}$ with~$A_{n}: M_{n}\to \Lin(\H)$
{\em{converges in the~$\mu_{g_{n}}$ measure}} to~$A : M\to \Lin(\H)$ if the operators are measurable in the operator norm topology and for any~$\delta>0$,
\[ \mu_{g_{n}} \big( \{x\in M_{n}: \|A_{n}(x)-A(\varphi_{n}(x))\|_{\Lin(\H)}>\delta\} \big) \to 0 \:. \]
A prime example for such operator-valued functions are the local correlation
operators~$F^f_n$.

The following lemma provides sufficient conditions guaranteeing RM convergence for a sequence of Riemannian metrics.

\begin{Lemma}\label{lem:conditions_RMC}
    Let~$(M_{n},g_{n})_{n\in\N}$ and~$(M,g)$ be closed rough Riemannian manifolds,~$\varphi_{n}: M_{n}\to M$ diffeomorphisms and~$(U_{n})_{n\in\N}$ the sequence of unitary maps given by~\eqref{eq:unitary_map}. Assume that the following conditions hold:
    \begin{itemize}[leftmargin=3em]
        \item[(i)]~$(\varphi_{n})_{\ast}\mu_{g_{n}}\to \mu_{g}$ weakly.
        \item[(ii)]~$\widehat{F}^{f}_{n}\to F^{f}$ in the~$\mu_{g_{n}}$ measure for any~$f\in C_{c}(\R)$.
    \end{itemize}
    Then $(M_{n},g_{n})\overset{\textrm{RM}}{\longrightarrow} (M,g)$.
\end{Lemma}
\begin{proof}
    Let~$f\in C_{c}(\R)$ be arbitrary. Weak convergence of~$(\widehat{F}^{f}_{n})_{\ast}\mu_{g_{n}}$ to~$(F^{f})_{\ast}\mu_{g}$ is equivalent to convergence of the corresponding integrals tested against an arbitrary bounded Lipschitz function~$\eta: \Lin(\H)\to \R$ (see Appendix~\ref{sec:preliminaries} and~\cite[Remark 8.3.1]{Bogachev}). By definition of the push-forward measure and using the triangle inequality
    \begin{align}\label{eq:mu_g_n_convergence}
        &\bigg|\int_{\Lin(\H)}\eta \:d((\widehat{F}^{f}_{n})_{\ast}\mu_{g_{n}})- \int_{\Lin(\H)}\eta \:d((F^{f})_{\ast}\mu_{g})  \bigg| =\bigg|\int_{M_{n}}\eta(\widehat{F}^{f}_{n})\:d\mu_{g_{n}} - \int_{M}\eta(F^{f})\:d\mu_{g}  \bigg|\nonumber\\
        &\leq\bigg|\int_{M_{n}}(\eta(\widehat{F}^{f}_{n})-\eta(F^{f}\circ \varphi_{n}))\:d\mu_{g_{n}} \bigg|+\bigg| \int_{M}\eta(F^{f})\:\big( d\mu_{g}-d((\varphi_{n})_{\ast}\mu_{g_{n}}) \big)  \bigg| \:.
    \end{align}
    The second term clearly vanishes in the limit~$n\to\infty$ due to weak convergence of~$(\varphi_{n})_{\ast}\mu_{g_{n}}$ to~$\mu_{g}$ (the map~$\eta\circ F^{f}$ is continuous because~$F^{f}$ is continuous and bounded). We now have a closer inspection of the first term. For the sake of conciseness, we abbreviate the integrand by~$f_{n}(x):=|\eta(\widehat{F}^{f}_{n}(x))-\eta(F^{f}(\varphi_{n}(x)))|$ with~$x\in M_{n}$. Since~$\eta$ is Lipschitz continuous, we have
    \begin{align*}
        f_{n}(x)\leq C \|\widehat{F}^{f}_{n}(x)-F^{f}(\varphi_{n}(x))\|_{\Lin(\H)} \:,
    \end{align*}
where~$C$ is the Lipschitz constant of~$\eta$.
    In particular, it follows that, for any~$\delta>0$,
    \begin{align*}
        \{f_{n}> \delta\}\subseteq \big\{\|\widehat{F}^{f}_{n}(x)-F^{f}(\varphi_{n}(x))\|_{\Lin(\H)}> \delta /C \big\}
    \end{align*}
    and thus,
    \begin{align}\label{eq:limit_mu_gn}
        \mu_{g_{n}} \Big( \big\{ f_{n}> \delta \big\} \Big) \leq \mu_{g_{n}} \Big(
        \Big\{ \|\widehat{F}^{f}_{n}(x)-F^{f}(\varphi_{n}(x))\|_{\Lin(\H)} > \frac{\delta}{C} \Big\} \Big) \overset{n\to\infty}{\to}0 \:,
    \end{align}
    where the right hand side tends to zero because~$\widehat{F}^{f}_{n}\to F^{f}$ in the~$\mu_{g_{n}}$ measure. It follows that
    \begin{align*}
        \int_{M_{n}}f_{n}(x)\:d\mu_{g_{n}}(x) &=\int_{\{f_{n}\leq \delta\}}f_{n}(x)\:d\mu_{g_{n}}(x) +\int_{\{f_{n}>\delta\}}f_{n}(x)\:d\mu_{g_{n}}(x) \\
        &\leq\delta\mu_{g_{n}}(M_{n})+2\|\eta\|_{\infty}\:\mu_{g_{n}}(\{f_{n}>\delta\})
    \end{align*}
Using~\eqref{eq:limit_mu_gn} and weak convergence of~$(\varphi_{n})_{\ast}\mu_{g_{n}}$ to~$\mu_{g}$ (which, integrating against the constant function~$u=1$, implies that~$\mu_{g_{n}}(M_{n})\to\mu_{g}(M)$), it follows that
\[ \limsup_{n\to\infty}\Big|\int_{M_{n}}f_{n}(x)d\mu_{g_{n}}(x) \Big|\leq  \limsup_{n\to\infty}\delta\mu_{g_{n}}(M_{n})= \delta \,\mu_g(M) \:. \]
    Taking the limit~$\delta\to0$ yields that also the first term in~\eqref{eq:mu_g_n_convergence} vanishes as~$n\to\infty$. In conclusion,~$(\widehat{F}^{f}_{n})_{\ast}\mu_{g_{n}}$ converges weakly to~$(F^{f})_{\ast}\mu_{g}$. Since~$f\in C_{c}(\R)$ is arbitrary, this implies RM convergence of~$(M_{n},g_{n})$ to~$(M,g)$ in view of~\eqref{eq:alternative_RMC}.
\end{proof}

\noindent
It can readily be verified that the first condition of the previous lemma is satisfied for sequences of closed Riemannian manifolds which converge in measure with uniform roughness.

In the following constructions (Lemma~\ref{lem:weak_conv}, Proposition~\ref{lem:eigenvalue_conv} and Theorem~\ref{theo:C0conv_RMconv})
we will consider a sequence of Riemannian metrics~$(g_{n})_{n\in\N}$ on a fixed closed manifold~$M$. Then, in Corollary~\ref{cor:C0conv_RMconv} these results will be applied to the metrics~$((\varphi_{n})_{\ast}g_{n})_{n\in\N}$ (with~$\varphi_{n}:M_{n}\to M$ a diffeomorphism).

The next lemma relates convergence of operators in the~$\mu_{{g}_{n}}$ and~$\mu_{g}$ measure.

\begin{Lemma}\label{lem:weak_conv}
    Let~$((M,g_{n}))_{n\in\N}$ be a sequence of closed Riemannian manifolds converging in measure to~$(M,g)$ with uniform roughness. Then the measures~$\mu_{g_{n}}$ converge weakly to~$\mu_{g}$ and, moreover, convergence of a sequence of operator-valued functions~$(A_{n})_{n\in\N}$ in the~$\mu_{g}$ measure implies convergence in the~$\mu_{g_{n}}$ measure.
\end{Lemma}
\begin{proof}
    In the first place, fix a chart~$(x,U)$ with~$U$ relatively compact. By the uniform roughness condition~\eqref{eq:ellipticity_condition}, continuity of~$h$ and relative compactness of~$U$, there exist constants~$C,C',A,B$ such that 
    \begin{align}\label{eq:det_comparison}
        A\leq C\sqrt{\det{h}}\leq \sqrt{\det(g)}, \quad \sqrt{\det(g_{n})}\leq C'\sqrt{\det{h}}\leq B   
    \end{align}
    a.e.\ for all~$n\in \N$. Since the map~$T\mapsto \sqrt{\det(T)}$, with~$T$ a positive definite~$(0,2)$-tensor, is continuous and~$g_{n}\to g$ in measure, also~$\sqrt{\det(g_{n})}$ converges to~$\sqrt{\det(g)}$ in measure (with respect to the standard Lebesgue measure on~$\R^{n}$) in the chart~$(x,U)$ and so
    \begin{align*}
     b_{n}:= \frac{\sqrt{\det(g_{n})}}{\sqrt{\det(h)}}\to b:= \frac{\sqrt{\det(g)}}{\sqrt{\det(h)}}\quad \textrm{in the }    \mu_{h} \textrm{ measure}
    \end{align*}
     Since the sequence~$(b_{n})_{n\in\N}$ is is bounded and converges in measure to~$b$, it converges in~$L^{1}_{\textrm{loc}}(M,h)$ (and even in~$L^{1}(M,h)$ by  compactness of~$M$). The measures~$\mu_{g_{n}}$ and~$\mu_{g}$ are absolutely continuous with respect to~$\mu_{h}$, so convergence in~$L^{1}(M,h)$ of the densities~$(b_{n})_{n\in\N}$ implies weak convergence of the sequence of measures (cf.\ \cite[Remark 2.24 and Lemma 2.25]{Clark}).

    For the second statement we note that, by compactness of~$M$ and the bounds~\eqref{eq:det_comparison}, there exists a constant~$C$ such that~$\mu_{g_{n}}\leq C\mu_{g}$ for all~$n\in\N$. It is then clear that if a sequence of operator-valued functions~$(A_{n})_{n\in\N}$, with~$A_{n}: M\to \Lin(\H)$ converges in the~$\mu_{g}$ measure to~$A$, then it also converges in the~$\mu_{g_{n}}$-measure. Indeed for any~$\delta>0$ it holds that
\begin{align*}
    \mu_{g_{n}}(\{\|A_{n}-A\|_{\Lin(\H)}>\delta\})\leq C\mu_{g}(\{\|A_{n}-A\|_{\Lin(\H)}>\delta\})\to 0 \:.
\end{align*}
This concludes the proof.
\end{proof}

The remaining ingredient required in order to establish the second condition of Lemma~\ref{lem:conditions_RMC} guaranteeing RM convergence is convergence of the corresponding sequence of eigenvalues. The following proposition yields convergence of the sequence of eigenvalues associated to~$\Delta_{g_{n}}$ for a sequence of Riemannian metrics converging in measure and satisfying the uniform roughness condition. The proof uses arguments similar to the ones employed in \cite[Proposition 1.1 and Proposition 1.3]{Kokarev} and \cite[Proposition 4.7 and 4.8]{Girouard_etal} (with the difference that these authors keep the metric fixed and consider a varying sequence of measures in the Rayleigh quotient).

\begin{Prp}\label{lem:eigenvalue_conv}
    Let~$((M,g_{n}))_{n\in\N}$ be a sequence of closed Riemannian manifolds converging in measure to~$(M,g)$ with uniform roughness. Then the corresponding eigenvalues of~$\Delta_{g_{n}}$ converge to those of~$\Delta_{g}$, i.e.\
    \begin{align*}
        \lambda_{k,n}\to\lambda_{k}\;.
    \end{align*}
    where~$\lambda_{k,n}$ and~$\lambda_{k}$ denote the~$k^\text{th}$ eigenvalue (with counting multiplicity) of~$\Delta_{g_{n}}$ and~$\Delta_{g}$ respectively.
\end{Prp}
\begin{proof}
    In the first place, we prove convergence of the eigenvalues. The Rayleigh quotient~$\textrm{Ray}_{g}$ and~$\textrm{Ray}_{g_{n}}$ associated to~$\Delta_{g}$ and~$\Delta_{g_{n}}$ are
    \begin{align*}
        &\textrm{Ray}_{g}(u):= \frac{F_{g}(u,u)}{\|u\|_{\H}^{2}},\quad \textrm{Ray}_{g_{n}}(u)=\frac{F_{g_{n}}(u,u)}{\|u\|_{\H_{n}}^{2}}
    \end{align*}
    for any non-zero~$u\in H^{1}(M,g)=H^{1}(M,g_{n})$ (by compactness of~$M$ and uniform roughness of the metrics). From the convergence of~$g_{n}$ to~$g$ in measure
it follows that~$F_{g_{n}}(u,u)\to F_{g}(u,u)$, $\|u\|_{\H_{n}}^{2}\to \|u\|_{\H}^{2}$ and thus~$\textrm{Ray}_{g_{n}}(u)\to \textrm{Ray}_{g}(u)$. For arbitrary~$k\in \N$, we let
\[ V_{k}:=\textrm{span}(u_{0,}u_{1},\ldots, u_{k})\subset \H = L^2(M, g) \:, \]
where~$(u_{i})_{i\in\N}$ is an orthonormal basis of~$\H$ consisting of eigenvectors of~$\Delta_{g}$. By the min-max principle (for details, see \cite[Theorem 3]{Colbois}) and using that the Rayleigh quotient is independent of normalization, it follows that
\begin{align*}
    &\lambda_{k,n}=\!\!\!\!\inf_{\substack{W\subset H^{1}(M)\\ \dim W=k+1}}
     \sup_{u\in W\setminus\{0\}} \!\textrm{Ray}_{g_{n}}(u)=\!\!\!\inf_{\substack{W\subset H^{1}(M)\\ \dim W=k+1}}
     \sup_{\substack{u\in W\setminus\{0\}\\ \|u\|_{\H}=1}} \!\textrm{Ray}_{g_{n}}(u)\leq \sup_{\substack{u\in V_{k}\setminus\{0\}\\ \|u\|_{\H}=1}} \!\textrm{Ray}_{g_{n}}(u)
\end{align*}
Thus
\begin{align}\label{eq:upp_bound}
        \limsup_{n\to\infty} \lambda_{k,n}\leq \limsup_{n\to\infty}\sup_{\substack{u\in V_{k}\setminus\{0\}\\\|u\|_{\H}=1}}\textrm{Ray}_{g_{n}}(u)= \sup_{\substack{u\in V_{k}\setminus\{0\}\\\|u\|_{\H}=1}}\textrm{Ray}_{g}(u)=\lambda_{k} \:,
    \end{align}
where the last expression follows from the fact that for any normalized vector~$u\in V_{k}$,~$\textrm{Ray}_{g}(u)\leq \lambda_{k}$ (with equality if~$u=u_{k}$), and we used that the limit of suprema is the supremum of the limit. The latter is due to uniform convergence of~$\textrm{Ray}_{g_{n}}(u)$ to~$\textrm{Ray}_{g}(u)$ for normalized~$u\in V_{k}$. Indeed, for any normalized~$u\in V_{k}$ we have that~$F_{g_{n}}(u,u)$ converges uniformly to~$F_{g}(u,u)$ because
\begin{align*}
    |F_{g_{n}}(u,u)-F_{g}(u,u)| &=\bigg| \sum_{i,j=0}^{k}c_{i}c_{j}(F_{g_{n}}(u_{i},u_{j})-F_{g}(u_{i},u_{j})) \bigg| \\
    &\leq \sum_{i,j=0}^{k} |F_{g_{n}}(u_{i},u_{j})-\lambda_{i}\delta_{ij}| \:,
\end{align*}
where we used that~$|c_{i}c_{j}|\leq 1$, and the right hand side tends to zero uniformly (note that the sum contains only finitely many terms, and for each of them we have~$F_{g_{n}}(u_{i},u_{j})\to \lambda_{i}\delta_{ij}$). Analogously, one sees that~$\|u\|_{\H_{n}}\to 1$ uniformly for any normalized~$u\in V_{k}$, and thus the same applies to~$\textrm{Ray}_{g_{n}}$, which justifies convergence of the suprema..

We next consider a subsequence of~$(\lambda_{k,n})_{n\in\N}$ (for simplicity denoted with the same symbol) converging to~$L:=\liminf_{n\to\infty}\lambda_{k,n}$.
We denote the corresponding sequence of~$\H_{n}$-normalized eigenvectors by~$(u_{k,n})_{n\in\N}$. By uniform roughness of the sequence of Riemannian metrics, this sequence is bounded in the~$H^{1}(M,g)$ norm: in fact, for any~$u\in H^{1}(M,g)$ there exists a constant (independent of~$n$ or~$u$) such that
    \begin{align*}
        \|u\|_{H^{1}(M,g)}^{2}=\|u\|_{\H}^{2}+F_{g}(u,u)\leq C(\|u\|_{\H_{n}}^{2}+F_{g_{n}}(u,u))
    \end{align*}
    Using~\eqref{eq:upp_bound} with~$u=u_{k,n}$ this implies that
    \begin{align}\label{eq:bounded_eigenvectors}
        \|u_{k,n}\|_{H^{1}(M,g)}^{2}\leq C(1+\lambda_{k,n})\implies \limsup_{n\to\infty}\|u_{k,n}\|_{H^{1}(M,g)}^{2}\leq C(1+\lambda_{k}) \:.
    \end{align}
This establishes that the sequence~$(u_{k,n})_{n\in\N}$ is bounded in the~$H^{1}(M,g)$ norm.
    By Banach-Alaoglu and Rellich-Kondrachov, there exists a subsequence (denoted again with the same symbol) converging~$H^{1}(M,g)$-weakly and~$\H$-strongly to
a function~$v_{k}\in \H$.

    Proceeding analogously for each~$i\in \{ 0,\ldots,k\}$ and choosing the sequence~$(u_{i,n})_{n\in\N}$ such that for each~$n\in\N$, the vectors~$(u_{j,n})_{j\in\{0,\ldots,k\}}$ are~$\H_{n}$-orthonormal, we obtain $\H$-orthonormal vectors~$(v_{i})_{i=0,\ldots,k}$,
because
    \begin{align*}
        \big|\delta_{ij}-(v_{i},v_{j})_{\H_{n}}\big|&=\big|(u_{i,n},u_{j,n})_{\H_{n}}-(v_{i},v_{j})_{\H_{n}}\big|=\big|(u_{i,n}-v_{i},u_{j,n})_{\H_{n}}+(v_{i},u_{j,n}-v_{j})_{\H_{n}}\big|\\
        &\leq \big\|u_{i,n}-v_{i} \big\|_{\H_{n}}+\|v_{i}\|_{\H_{n}} \big\|u_{j,n}-v_{j} \big\|_{\H_{n}}\to0\\
        \implies (v_{i},v_{j})_{\H}&=\lim_{n\to\infty}(v_{i},v_{j})_{\H_{n}}=\delta_{ij}\:,
    \end{align*}
    where we used that, by uniform roughness of the metrics, there exists a constant such that~$\|u_{i,n}-v_{i}\|_{\H_{n}}\leq C\|u_{i,n}-v_{i}\|_{\H}\to0$ and~$(w,w')_{\H_{n}}\to (w,w')_{\H}$ (by convergence in measure). We denote the span of~$(v_{i})_{i=0,\ldots,k}$
by~$V'_{k}\subset \H$.
    
    We now show that for any sequence~$(w_{n})_{n\in\N}$ in~$H^{1}(M,g)$ converging weakly to~$w\in H^{1}(M,g)$, the sequence of functionals~$F_{g_{n}}$ satisfies the inequality
    \begin{align}\label{eq:weak_conv_functionals}
        F_{g}(w,w)\leq \liminf_{n\to\infty} F_{g_{n}}(w_{n},w_{n}) \:.
    \end{align}
This inequality follows from the non-negativity of the functional, because for arbitrary~$n\in \N$,
    \begin{align}\label{eq:non_negative_difference}
        &0\leq F_{g_{n}}(w_{n}-w,w_{n}-w)=F_{g_{n}}(w_{n},w_{n})+F_{g_{n}}(w,w)-2 F_{g_{n}}(w_{n},w)\nonumber\\
        &\implies F_{g_{n}}(w_{n},w_{n})\geq -F_{g_{n}}(w,w)+2F_{g_{n}}(w_{n},w)
    \end{align}
    and thus
    \begin{align*}
        F_{g_{n}}(w_{n},w)-F_{g}(w,w)&=\int_{M}\langle dw_{n},a_{n}dw\rangle_{g} \:d\mu_{g}-\int_{M}\langle dw,dw\rangle_{g}\;d\mu_{g}\\
        &=\int_{M}\langle dw_{n}-dw,dw\rangle_{g}\: d\mu_{g}+\int_{M}\langle dw_{n},(a_{n}-1)dw\rangle_{g} \:d\mu_{g} \:,
    \end{align*}
    where~$a_{n}(x): T^{\ast}M\to T^{\ast}M$ involves the metric coefficients of~$g_{n}$ and~$g$, and is essentially bounded. The first term of the previous expression vanishes when~$n\to\infty$ by weak continuity of the scalar product~$\langle\cdot,\cdot\rangle$ in each separate slot together with weak convergence of~$dw_{n}$ to~$dw$. Analogously, the second term vanishes by convergence in measure of~$g_{n}$ to~$g$ and uniform roughness. Therefore, the right-hand side of~\eqref{eq:non_negative_difference} converges to~$F_{g}(w,w)$ and, taking the~$\liminf$, the inequality~\eqref{eq:weak_conv_functionals} follows.

    As a final step, we express an arbitrary non-zero vector~$u\in V_{k}'$ in terms of the basis vectors~$(v_{i})_{i=0,\ldots,k}$ and coefficients~$(c_{i})_{i=0,\ldots,k}$ as~$u=\sum_{i=0}^{k}c_{i}v_{i}$. Since each basis vector~$v_{i}$ is the weak~$H^{1}$-limit of a sequence~$(u_{i,n})_{n\in\N}$ and~$V_{k}'$ is finite dimensional, the sequence~$(w_{n})_{n\in\N}$, with~$w_{n}:=\sum_{i=0}^{k}c_{i}u_{i,n}$, converges~$H^{1}(M,g)$-weakly to~$u$. Then, applying the inequality~\eqref{eq:weak_conv_functionals}, we obtain
    \begin{align*}
        F_{g}(u,u)&\leq \liminf F_{g_{n}}(w_{n},w_{n})
    \leq \liminf_{n\to\infty}F_{g_{n}} \bigg( \sum_{i=0}^{k}c_{i}u_{i,n},\sum_{j=0}^{k}c_{j}u_{j,n} \bigg) \\[-0.9em]
    &=\liminf_{n\to\infty}\sum_{i=0}^{k}|c_{i}|^{2}\lambda_{_{i,n}} \leq L\sum_{i=0}^{k}|c_{i}|^{2}=L\|u\|_{\H}^{2} \:.
    \end{align*}
    Thus,~$\textrm{Ray}_{g}(u)\leq L$ for any~$u\in V_{k}'\setminus\{0\}$ and, by the min-max principle,~$\lambda_{k}\leq L$. Together with the inequality~\eqref{eq:upp_bound},
    we conclude that~$\lambda_{k,n}\to \lambda_{k}$ as claimed.
\end{proof}

\begin{Remark}\rm{
We note that the results of~\cite{Kuwae_Shioya} might provide an alternative proof of the previous proposition. However, this would make it necessary to verify
additional technical assumptions, as we now outline.
The first condition to verify would be that for every~$u\in H^{1}(M,g)$ there exists a sequence~$(u_{n})_{n\in\N}$ in~$H^{1}(M,g_{n})$ converging strongly to~$u$ (in the sense of~\cite[Definition~2.4]{Kuwae_Shioya}) with~$\limsup_{n\to\infty}F_{g_{n}}(u_{n},u_{n})\leq F_{g}(u,u)$. Such a statement together with the lower bound inequality~\eqref{eq:weak_conv_functionals} would imply Mosco convergence of the sequence of functionals~$(F_{g_{n}})_{n\in\N}$ to~$F_{g}$. 
Moreover, one would have to show that the sequence of functionals is asymptotically compact (cf.~\cite[Definition 2.12]{Kuwae_Shioya}).
If these conditions were met, Theorems~2.4 and~2.6 in \cite{Kuwae_Shioya} would imply convergence of the spectrum of the Laplacian for metrics converging in measure with uniform roughness.

Here we do not follow this path, also because our method has the advantage that
it gives the inequalities~\eqref{eq:bounded_eigenvectors} and~\eqref{eq:weak_conv_functionals}, which will also be needed in the theorem that follows.
$~\quad$ \hfill \QEDrem
}\end{Remark}

We can now state the main result of this section, which provides sufficient conditions for RM convergence for a sequence of closed Riemannian manifolds.
\begin{Thm}\label{theo:C0conv_RMconv}
    Let~$\big( (M,g_{n}) \big)_{n\in\N}$ be a sequence of closed Riemannian manifolds converging in measure to~$(M,g)$ with uniform roughness. Then the sequence~$\big( (M,g_{n}) \big)_{n\in\N}$ also converges to~$(M,g)$ in the RM sense.
\end{Thm}
\begin{proof}
    
    In the first place, we recall that the map~$F^{f}:M\to\F$ is continuous for all~$f\in C_{0}(R)$ and that, by Lemma~\ref{lem:weak_conv}, the measures~$\mu_{{g}_{n}}$ converge to~$\mu_{g}$ weakly.
Our task is to show that~$\widehat{F}^{f}_{n}\to F^{f}$ in the~$\mu_{g_{n}}$ measure,
because then Lemma~\ref{lem:conditions_RMC} yields RM convergence. Given~$f\in C_{c}(\R)$, we choose a real number~$\Lambda>\textrm{supp}(f)$ with~$\Lambda\not\in \sigma(\Delta_{g})$. Then the Laplacian~$\Delta_{g}$ has a finite number~$N\in\N$ of eigenvalues below~$\Lambda$ (counting multiplicities). By convergence of the eigenvalues (see Lemma~\ref{lem:eigenvalue_conv}) it follows that, for~$n$ sufficiently large, also~$\Delta_{g_{n}}$ has~$N$ eigenvalues below~$\Lambda$.
    
    Let~$(u_{j,n})_{j\in\N}$ be an orthonormal basis of~$\H_{n}$ of eigenfunctions of~$\Delta_{g_{n}}$, and similarly~$(u_j)_{j \in \N}$ an $\H$-orthonormal basis of
    eigenfunctions of~$\Delta_g$. We introduce the maps
    \begin{align*}
        &u^{f}_{\cdot}: M\to \H,\quad x\mapsto u^{f}_{x}:=\sum_{j=0}^{N-1}f(\lambda_{j})\:u_{j}(x) \:u_{j}\\
        &\widehat{u}^{f}_{n,\cdot}: M\to \H,\quad x\mapsto\widehat{u}^{f}_{n,x}:=\sum_{j=0}^{N-1}{f(\lambda_{j,n})\:u_{j,n}(x)} \:U_{n}(u_{j,n})
    \end{align*}
with~$U_n$ as in~\eqref{eq:unitary_map} (recall that the eigenfunctions~$u_j$
and~$u_{j,n}$
are H\"older continuous as established in the proof of Lemma~\ref{lem:regularization_op}
 and can therefore be evaluated pointwise).
    For such maps~$u_{\cdot}: M\to\H$ one can consider the following norm (cf.\ \cite[Section 5.4]{Ambrosio_et_al}):
\[ \|u_{\cdot}\|_{L^{2}(M,g;\H)}^{2}:=\int_{M}\|u_{x}\|_{\H}^{2}\:d\mu_{g}(x) \:. \]
    We now prove that~$\widehat{u}^{f}_{n,\cdot}\to u^{f}_{\cdot}$ in the~$L^{2}(M,g;\H)$ norm. Since the sequence of orthonormal eigenvectors~$(u_{j,n})_{n\in\N}$ is bounded in the~$H^{1}(M,g)$ norm (cf.~\eqref{eq:bounded_eigenvectors}), there exists a subsequence (denoted with the same symbol) converging $H^{1}(M,g)$-weakly and~$\H$-strongly to a vector~$v_{j}\in \H$. In the first place, we prove that along such a subsequence
\[ U_{n}(u_{j,n})\to v_{j}\quad \textrm{in }\H \:. \]
This follows from the triangle inequality,
    \begin{align*}
        \big\|U_{n}u_{j,n}-v_{j}\big\|_{\H}&=\big\|w_{n}u_{j,n}-v_{j}\big\|_{\H}\leq \big\|w_{n}(u_{j,n}-v_{j})\big\|_{\H}+\big\|(w_{n}-1)v_{j}\big\|_{\H}\\
        &\leq \|w_{n}\|_{L^{\infty}}\big\|u_{j,n}-v_{j}\big\|_{\H}+\big\|(w_{n}-1)v_{j}\big\|_{\H} \:,
    \end{align*}
    where, in the limit~$n\to\infty$, the second term vanishes since~$w_{n}\to1$ in measure (recall that~$w_{n}$ was introduced in~\eqref{eq:unitary_map}) and the same applies to the first term by strong convergence of the subsequence. Moreover, norm-continuity of the scalar product together with unitarity of the maps~$U_{n}$ imply that~$(v_{j})_{j\in\{0,\ldots,N-1\}}$ is an orthonormal basis of an~$N$ dimensional subspace of~$\H$:
    \begin{align*}
        (v_{j},v_{k})_{\H}=\lim_{n\to\infty} \big( U_{n}u_{j,n},U_{n}u_{k,n} \big)_{\H}=\lim_{n\to\infty} \big( u_{j,n},u_{k,n} \big)_{\H_{n}}=\delta_{jk} \:.
    \end{align*}

    Secondly, we show that~$(v_{j})_{j\in\{0,\ldots,N-1\}}$ is an eigenbasis of a spectral subspace of~$\Delta_{g}$. By the same argument as the one used in the proof of~$\eqref{eq:weak_conv_functionals}$, if~$v_{n}\rightharpoonup v$ in~$H^{1}(M,g)$, then~$F_{g_{n}}(v_{n},u)\to F_{g}(v,u)$ (with~$u\in H^{1}(M,g)$ arbitrary). Therefore, it follows that   
    \begin{align*}
    (\Delta_g v_j, u)_\H &=
        F_{g}(v_{j},u)=\lim_{n\to\infty}F_{g_{n}}(u_{j,n},u)=\lim_{n\to\infty}\lambda_{j,n}(u_{j,n},u)_{\H_{n}} \\
        &=\lim_{n\to\infty}\lambda_{j,n} \big( U_{n}u_{j,n},U_{n}u \big)_{\H} =\lim_{n\to\infty}\lambda_{j,n}\: \big(U_{n}u_{j,n},w_{n}u \big)_{\H} =\lambda_{j}\:(v_{j},u)_{\H} \:,
    \end{align*}
showing that~$v_j$ is indeed an eigenfunction of~$\Delta_g$ with eigenvalue~$\lambda_j$.

    In the third place, the considered subsequence~$(\widehat{u}^{f}_{n,\cdot})_{n\in\N}$ converges in~$L^{2}(M,g;\H)$ to 
    \begin{align}\label{eq:u_prime}
        u'^{f}_{\cdot}:=\sum_{j=0}^{N-1}{f(\lambda_{j})v_{j}(x)}v_{j} \:,
    \end{align}
because~$f(\lambda_{j,n})\to f(\lambda_{j})$ (by continuity of~$f$) and, as proven before,~$U_{n}(u_{j,n})\to v_{j}$ and~$u_{j,n}\to v_{j}$ in~$\H$.

    Finally, we prove that~$u'^{f}=u^{f}$. Given an eigenvalue~$\lambda<\Lambda$ of~$\Delta_{g}$, let~$I_{\lambda}:=\{j\leq N-1: \lambda_{j}= \lambda\}\subset \N$ (the cardinality of this set is the multiplicity of~$\lambda$). Then~$(v_{j})_{j\in I_{\lambda}}$ and~$(u_{j})_{j\in I_{\lambda}}$ are~$\H$-orthonormal bases of the same eigenspace of~$\Delta_{g}$. Therefore, there exist coefficients~$c_{jk}$ such that
    \begin{align*}
    v_{j}=\sum_{k\in I_{\lambda}}c_{jk}u_{k}
    \end{align*}
    As the coefficients~$c_{jk}$ form an orthogonal matrix, it follows for almost all~$x\in M$,
\begin{align}\label{eq:basis_comparison}
    \sum_{j\in I_{\lambda}}{v_{j}(x)}\: v_{j}=\sum_{k,l\in I_{\lambda}}\sum_{j\in I_{\lambda}}c_{jk}\,{c_{jl}}\,{u_{l}(x)}\,u_{k} =\sum_{k,l\in I_{\lambda}}\delta_{kl}\:{u_{l}(x)}\:u_{k}=\sum_{k\in I_{\lambda}}{u_{k}(x)}\: u_{k} \:.
\end{align}
In particular, summing over all eigenvalues below~$\Lambda$, it follows that~$u'^{f}_{x}=u^{f}_{x}$. Convergence of the subsequence in~$L^{2}(M,g;\H)$ can then be upgraded to convergence of the full sequence: even if each individual~$v_{j}$ might depend on the extracted subsequence~$(u_{j,n_{k}})_{k\in\N}$, the collection~$\{v_{j}\}_{j\leq N-1}$ still forms an eigenbasis of an~$N$-di\-men\-sio\-nal spectral subspace of~$\Delta_{g}$. Therefore, for a different collection~$\{\tilde{v}_{j}\}_{j\leq N-1}$ (limit of a different subsequence of~$(u_{j,n})_{n\in\N}$), the relations~\eqref{eq:basis_comparison} still hold. Therefore, also in this case~$\tilde{u}^{f}=u^{f}$ (with~$\tilde{u}^{f}$ as in~\eqref{eq:u_prime} but considering~$\tilde{v}_{j}$ instead of~$v_{j}$). This implies that the original sequence~$\widehat{u}^{f}_{n,\cdot}$ converges.

It remains to prove that~$\widehat{F}^{f}_{n}\to F^{f}$ in the~$\mu_{g_{n}}$ measure. By the Chebyshev inequality (cf.\ \cite[Theorem 2.5.3]{Bogachev}), for any~$\delta>0$,
\[ \mu_{g} \Big( \big\{x\in M: \|\widehat{u}^{f}_{n,x}-u^{f}_{x}\|_{\H}>\delta \big\} \Big)
        \leq \frac{1}{\delta^{2}}\int_{M}\|\widehat{u}^{f}_{n,x}-u^{f}_{x}\|_{\H}^{2} \:d\mu_{g}(x)\:, \]
where the right hand side tends to zero as~$n\to\infty$ by the previously proven convergence. Viewing~$\widehat{u}^{f}_{n,\cdot}$ and~$u^{f}_{\cdot}$ as maps from the finite measure space~$(M,\mu_{g})$ into the separable metric space~$(\H,\| \|_{\H})$, this implies that~$\widehat{u}^{f}_{n,\cdot}$ converges to~$u^{f}_{\cdot}$ in the~$\mu_{g}$ measure (for the considered notion of convergence in measure, see \cite[Exercise~7.14.73]{Bogachev} or \cite[Section 5.4]{Ambrosio_et_al}). Since~$Q : \H \to \Lin(\H), v\mapsto
(\cdot, v)_{\H}\, v$ is a continuous map (which preserve convergence in measure, cf.\ \cite[Exercise~7.14.74]{Bogachev}), it follows that~$\widehat{F}^{f}_{n}:=Q(\widehat{u}^{f}_{n,\cdot})$ converges to~$F^{f}=Q(u^{f}_{\cdot})$ in~$\mu_{g}$ measure and, by Lemma~\ref{lem:weak_conv}, also in the~$\mu_{g_{n}}$ measure. Thus  both conditions in Lemma~\ref{lem:conditions_RMC} are satisfied, completing the proof of RM convergence.
\end{proof}

\begin{Remark} \label{remallen-sormani} \rm{
It is worth comparing Theorem~\ref{theo:C0conv_RMconv} to Theorem 1.2 in \cite{Allen_Sormani2020}. The latter establishes the following result: consider a sequence of continuous metrics~$(g_{n})_{n\in\N}$ on a closed Riemannian manifold which satisfy the pointwise bounds
\begin{align}\label{eq:uniform_bounds_g}
    \Big( 1- \frac{1}{n} \Big)\: g_{0}\leq g_{n}\leq C g_{0} \:,
\end{align}
where~$g_{0}$ is a smooth metric and~$C$ a constant. If this sequence converges in the~$L^{p}$ sense (equivalent to convergence in measure, cf.\ Remark~\ref{rem:Lpconv} for~$p<\infty$) to~$g_{0}$ or if their volumes converge, then they also converge in the measured Gromov-Hausdorff sense as well as in the volume preserving intrinsic flat sense.

One important difference between this result and Theorem~\ref{theo:C0conv_RMconv} (apart from the regularity class of the metrics and the obtained convergence) is that~\eqref{eq:uniform_bounds_g} requires a lower bound for the sequence of metrics which approaches the limiting metric. In contrast, uniform roughness allows for an arbitrary fixed lower bound (uniform in~$n$). This distinction will be illustrated further in Example~\ref{ex:noGH}, where we shall consider a sequence of metrics which is uniformly rough but fails to satisfy~\eqref{eq:uniform_bounds_g}. \hfill \QEDrem
}\end{Remark}

Applying the previous theorem to sequences of manifolds gives the following result.
\begin{Corollary}\label{cor:C0conv_RMconv}
    Let~$\big( (M_{n},g_{n}) \big)_{n\in\N}$ be a sequence of closed Riemannian manifolds converging in measure with uniform roughness to~$(M,g)$. Then~$(M_{n},g_{n})$ converges to~$(M,g)$ in the RM sense.
\end{Corollary}
\begin{proof}
    Let~$\tilde{g}_{n}:=(\varphi_{n})_{\ast}g_{n}$, where~$\varphi_{n}: M_{n}\to M$ is the diffeomorphism provided by convergence in measure. Moreover, consider the Hilbert spaces,
    \begin{align*}
        \Tilde{\H}_{n}:=L^{2}(M,\tilde{g}_{n}), \quad \H_{n}:=L^{2}(M_{n},g_{n})
    \end{align*}
as well as the RM triples~$(M,\H,\rho^{f})$ and~$(M,\Tilde{\H}_{n},\tilde{\rho}^{f}_{n})$, with~$f\in C_{c}(\R)$, induced respectively by~$(M,g)$ and~$(M,\tilde{g}_{n})$.
By Theorem~\ref{theo:C0conv_RMconv}, we know that~$(M,\tilde{g}_{n})\overset{RM}{\to}(M,g)$ and thus there exist unitary maps~$\Tilde{U}_{n}: \Tilde{\H}_{n}\to\H$ such that for every~$f\in C_{c}(\R)$, we have~$(\Tilde{\Phi}_{n})_{\ast}\tilde{\rho}^{f}_{n}\rightharpoonup \rho^{f}$, where~$\Tilde{\Phi}_{n}: \Lin(\Tilde{\H}_{n})\to \Lin(\H)$ with~$ \Tilde{\Phi}_{n}A:=\Tilde{U}_{n}A\Tilde{U}_{n}^{-1}$.
    
    Note that the map 
    \begin{align}\label{eq:unitary_corollary}
        I_{n}: \H_{n}\to \Tilde{\H}_{n}, \quad I_{n}(u):= u\circ \varphi_{n}^{-1}
    \end{align}
    is unitary because~$(\varphi_{n})_{\ast}\mu_{g_{n}}=\mu_{\tilde{g}_{n}}$. This also implies that~$F_{g_{n}}(I_{n}^{-1}u,I_{n}^{-1}v)=F_{\tilde{g}_{n}}(u,v)$ for~$u,v\in H^{1}(M,g_{n})$. It follows that, for any~$u\in H^{1}(M,\tilde{g}_{n})$ and~$v\in I_{n}(D(\Delta_{g_{n}}))$,
    \begin{align*}
    & F_{\tilde{g}_{n}}(u,v)=F_{g_{n}}(I_{n}^{-1}u,I_{n}^{-1}v)=(I_{n}^{-1}u,\Delta_{g_{n}}I_{n}^{-1}v)_{\H_{n}}=(u,I_{n}\Delta_{g_{n}}I_{n}^{-1}v)_{\tilde{\H}_{n}} \:.
\end{align*}
Moreover, since~$I_{n}\Delta_{g_{n}}I_{n}^{-1}$ is self-adjoint (using that unitary maps preserve self-adjoint\-ness) on~$I_{n}(D(\Delta_{g_{n}}))\subset\tilde{\H}_{n}$, uniqueness of the Laplacian implies that~$\Delta_{\tilde{g}_{n}}=I_{n}\Delta_{g_{n}}I_{n}^{-1}$ and~$D(\Delta_{\tilde{g}_{n}})=I_{n}(D(\Delta_{g_{n}}))$. By the properties of the functional calculus, we have
\begin{align*}
    f(\Delta_{\tilde{g}_{n}})=I_{n}f(\Delta_{{g}_{n}})I_{n}^{-1} \:.
\end{align*}
It follows that the operator~$\Tilde{R}^{f}_{n}:=f(\Delta_{\tilde{g}_{n}})$ is related to~$R^{f}_{n}$ by
\begin{align*}
    \Tilde{R}^{f}_{n}(\varphi_{n}(x))(I_{n}u)=(I_{n}R^{f}_{n}I_{n}^{-1}I_{n}u)(\varphi_{n}(x))=(R^{f}_{n}u)(x)\implies \Tilde{R}^{f}_{n}(\varphi_{n}(x))I_{n}=R^{f}_{n}(x)
\end{align*}
where~$u\in\H_{n}, x\in M_{n}$ (recall that~$\Tilde{R}^{f}_{n}(y)u:=(\Tilde{R}^{f}_{n}u)(y)$ for~$u\in \Tilde{\H}_{n}$ and~$y\in M$). Therefore, the corresponding local correlation operators satisfy the relations
\[ \tilde{F}^{f}_{n}(\varphi_{n}(x)):= \big( \Tilde{R}^{f}_{n}(\varphi_{n}(x)) \big)^{\ast}\Tilde{R}^{f}_{n} \big(\varphi_{n}(x) \big)=I_{n}{F}^{f}_{n}(x)I_{n}^{-1} \]
and thus
\begin{align}\label{eq:corelation_relation}
\Tilde{F}^{f}_{n}\circ \varphi_{n}=\Tilde{\Psi}_{n}\circ F^{f}_{n}
\end{align}
with~$\Tilde{\Psi}_{n}: \Lin(\H_{n})\to \Lin(\Tilde{\H}_{n})$ and~$\Tilde{\Psi}_{n}(A):= I_{n}AI_{n}^{-1}$. It follows that~$\tilde{\rho}^{f}_{{n}}:=(\Tilde{F}^{f}_{n})_{\ast}\mu_{\tilde{g}_{n}}$ can be expressed as
\begin{align*}
    \tilde{\rho}^{f}_{{n}}&=(\Tilde{F}^{f}_{n})_{\ast}\mu_{\tilde{g}_{n}}=(\Tilde{F}^{f}_{n})_{\ast}(\varphi_{n})_{\ast}\mu_{{g}_{n}}=(\Tilde{F}^{f}_{n}\circ \varphi_{n})_{\ast}\mu_{{g}_{n}}=(\Tilde{\Psi}_{n}\circ F^{f}_{n})_{\ast}\mu_{g_{n}}=(\Tilde{\Psi}_{n})_{\ast}\rho^{f}_{n} \:.
\end{align*}
Finally, we use the previous expression to obtain
\begin{align*}
    (\Tilde{\Phi}_{n})_{\ast}\tilde{\rho}^{f}_{n}=
    (\Tilde{\Phi}_{n}\circ\Tilde{\Psi}_{n})_{\ast}\rho^{f}_{n}=({\Phi}_{n})_{\ast}\rho^{f}_{n} \:,
\end{align*}
where~$U_{n}:=\Tilde{U}_{n}I_{n} : \H_{n}\to \H$ is unitary and~${\Phi}_{n}: \Lin({\H}_{n})\to \Lin(\H)$ with~${\Phi}_{n}A:=U_{n}AU_{n}^{-1}$. We conclude that
\begin{align*}
(\Phi_{n})_{\ast}\rho^{f}_{n}=(\Tilde{\Phi}_{n})_{\ast}\tilde{\rho}^{f}_{n}\rightharpoonup\rho^{f},
\end{align*}
proving that~$(M_{n},g_{n})\overset{RM}{\to}(M,g)$.
\end{proof}

\section{Examples}\label{sec:examples}
We now illustrate our constructions and results by a few examples.

\begin{Example} \label{exdirac} {\em{ Given a smooth manifold~$(M, g)$, we
choose~$\H_n = L^2(M, g)$. For a function~$f \in C_c(\R)$,
we introduce the RM family by inserting a factor~$1/n$ into the local correlation
operator in Definition~\ref{def:RM_triple}, i.e.\ 
\begin{align*}
    \begin{cases}
        &\rho_n^{f}:=(F^{f}_n)_{\ast}\mu_{g}, \quad \textrm{with}\quad  F_n^{f}: M\to \F,\; F^{f}_n(x):= \displaystyle  \frac{1}{n}\: (R^{f}(x))^{\ast}(R^{f}(x))\\
        &R^{f}=f(\Delta_{g}) \:.
    \end{cases}
\end{align*}
Choosing trivial unitary identifications~$U_n=\1$, this sequence of
measures converges weakly to the Dirac measures~$\rho^f=\delta_0$ supported
at~$0 \in \F$. Hence the family converges in the RM sense
to the triple~$(X, L^2(M, g), \rho^f)$, where~$X$ can be chosen as a one-pointed space,
for example $X:=\supp \rho^f = 0$.
This example shows that the RM limit of manifolds allows for the description of
collapse phenomena, which typically leave the class manifolds.
}} \hfill \QEDrem
\end{Example}

\begin{Example}\label{ex:nomeasureconv}\rm{
We next give an example of a sequence of uniformly rough metrics~$(g_{n})_{n\in\N}$ on a fixed manifold which do not converge in measure (and thus also not in the~$L^{p}$ sense for any finite~$p$) but do converge in the RM sense.

    Let~$M=\mathbb{S}^{1}$ with metric~$g=d\theta^{2}$ and consider the map~$\psi_{n}: M\to M$
    \begin{align}\label{eq:example_isometry}
        \psi_{n}(\theta)=\theta+\frac{a}{n}\sin{n\theta}
    \end{align}
    where~$a\in(0,1)$. Since~$d\psi_{n}(\theta)= 1+a\cos{n\theta}$ does not vanish, also the inverse of~$\psi_{n}$ is differentiable. Consider now the following sequence of metrics
    \begin{align*}
        g_{n}=(\psi_{n})^{\ast}g=(1+a\cos{n\theta})^{2}\:g \:.
    \end{align*}
    By construction, the mapping~$\psi_{n}: (M,g_{n})\to (M,g)$ is an isometry. The obtained sequence~$(g_{n})_{n\in\N}$ is uniformly rough but, as is readily verified going back
    to Definition~\ref{def:uniform_conv}, $g_{n}$ does {\em{not}} converge to~$g$ in measure,
    because the oscillatory terms do not drop out in the limit.
    
    Nevertheless,~$(M,g_{n})\to (M,g)$ in the RM sense. 
    To verify this, given~$f\in C_{c}(\R)$ we consider the RM triples~$(M,\H,\rho^{f})$ and~$(M,\H_{n},\rho_{n}^{f})$ induced by~$(M,g)$ and~$(M,g_{n})$, respectively.
    Then the mapping~$U_n$ defined by
\[ U_{n}: L^{2}(M,g_{n})\to L^{2}(M,g),\quad U_{n}u=u\circ \psi_{n}^{-1} \]
    is unitary, as follows using that~$\mu_{g}=(\psi_{n})_{\ast}\mu_{g_{n}}$:
    \begin{align*}
        \|U_{n}u\|_{L^{2}(M,g)}^{2} &=\int_{M}|u\circ \psi_{n}^{-1}|^{2}\,d\mu_{g} =\int_{M}|u\circ \psi_{n}^{-1}|^{2}\,d((\psi_{n})_{\ast}\mu_{g_{n}}) \\
        &=\int_{M}|u|^{2}\,d\mu_{g_{n}}=\|u\|_{L^{2}(M,g_{n})}^{2} \:.
    \end{align*}
    Note that the unitary map~$U_{n}$ is analogous to the one given by~\eqref{eq:unitary_corollary}. Using expression~\eqref{eq:corelation_relation} relating the correlations operators~$F^{f}_{n}$ and~$F^{f}$, it follows that, for every~$f\in C_{c}(\R)$,
    \begin{gather}\label{eq:unitary_conjugation}
        F^{f}(\psi_{n}(\theta))=U_{n}F^{f}_{n}(\theta)U_{n}^{-1}=(\Phi_{n}\circ F^{f}_{n})(\theta)\nonumber\\
        \implies (\Phi_{n})_{\ast}\rho^{f}_{n}=(\Phi_{n}\circ F^{f}_{n})_{\ast}\mu_{g_{n}}=(F^{f}\circ\psi_{n})_{\ast}\mu_{g_{n}}=\rho^{f} \:.
    \end{gather}
Hence the sequence of measures~$(\Phi_{n})_{\ast}\rho^{f}_{n}$ is constant
and thus clearly converges for any~$f\in C_{c}(\R)$, which implies RM convergence. Note that in this example, each RM triple~$(M,\H_{n},\rho_{n}^{f})$ is unitarily equivalent to~$(M,\H,\rho^{f})$.

We now give a similar example with the additional feature that the RM triples $(M, \H_n, \rho_n^f)$
are not all unitarily equivalent to~$(M, \H, \rho^f)$. To this end, we consider the
metrics
\begin{align*}
        \tilde{g}_{n}=c_{n}\,g_{n} \quad \textrm{with} \quad c_{n}=1+\frac{1}{n} \:.
    \end{align*}
Now the RM triples~$(M,\H_{\tilde{g}_{n}},\rho_{\tilde{g}_{n}}^{f})$ induced by~$(M,\tilde{g}_{n})$ are not unitarily equivalent to~$(M,\H,\rho^{f})$. Indeed, this is due to the fact that
the total volumes do not agree,
    \begin{align*}
        \mu_{\tilde{g}_{n}}(M)=\sqrt{c_{n}}\,\mu_{g_{n}}(M)\neq \mu_{g}(M) \:.
    \end{align*}
Again, $(M,\tilde{g}_{n})$ is uniformly rough but does not converge in measure to~$(M,g)$. We consider the sequence~$(M,\H_{c_{n}g},\rho_{c_{n}g}^{f})$ induced by~$(M,c_{n}g)$ with~$f\in C_{c}(\R)$ arbitrary. In order to show RM convergence, note that~$c_{n}\,g$ converges uniformly to~$g$. By Theorem~\ref{theo:C0conv_RMconv},~$(M,c_{n}g)\to (M,g)$ in the RM sense and so there exist unitary operators~$\tilde{U}_{n}: L^{2}(M,c_{n}g)\to L^{2}(M,g)$ such that for every~$f\in C_{c}(\R)$,
    \begin{align*}
        (\tilde{\Phi}_{n})_{\ast}\rho^{f}_{c_{n}g}\rightharpoonup \rho^{f} \:,
    \end{align*}
    where~$\tilde{\Phi}_{n}(A):=\tilde{U}_{n}A\tilde{U}_{n}^{-1}$ for all~$A\in \Lin(\H_{c_{n}g})$. Moreover, by construction,~$\tilde{g}_{n}=\psi_{n}^{\ast}(c_{n}g)$, 
so that the mapping~$\psi_{n}$ 
given again by~\eqref{eq:example_isometry} is an isometry from~$(M,\tilde{g}_{n})$ to~$(M,c_{n}g)$. It gives rise to a unitary map~$I_{n}: L^{2}(M,\tilde{g}_{n})\to L^{2}(M,c_{n}g)$,
which is again of the form~$I_{n}u=u\circ \psi_{n}^{-1}$ (with corresponding unitary conjugation map~$\Phi_{n}$).  Again applying~\eqref{eq:unitary_conjugation}, we
conclude that~$\rho^{f}_{c_{n}g}=(\Phi_{n})_{\ast}\rho^{f}_{\tilde{g}_{n}}$. Finally, consider the unitary map~$V_{n}:=\tilde{U}_{n}I_{n}$ with associated conjugation map~$\Psi_{n}$.
Then
    \begin{align*}
        (\Psi_{n})_{\ast}\rho^{f}_{\tilde{g}_{n}}=(\tilde{\Phi}_{n})_{\ast}((\Phi_{n})_{\ast}\rho^{f}_{\tilde{g}_{n}})=(\tilde{\Phi}_{n})_{\ast}\rho^{f}_{c_{n}g}\rightharpoonup\rho^{f}_{g} \:,
    \end{align*}
showing that the sequence~$(M,\tilde{g}_{n})$ converges in the RM sense to~$(M,g)$.
\hfill \QEDrem
}\end{Example}

\begin{Example} {\em{ Our next example illustrates that
uniform roughness together with volume convergence do not imply RM convergence.

 Let~$M$ be a sphere,~$\Omega$ the standard round metric on the sphere and~$g$ a smooth metric with non-constant Gaussian curvature (e.g.\ an ellipsoid) but with the same volume,
\begin{align*}
    \mu_{\Omega}(M)=\mu_{g}(M) \:.
\end{align*}
Consider the sequence~$(g_{n})_{n\in\N}$ with~$g_{n}=g$, which is clearly uniformly rough and satisfies that~$\mu_{g_{n}}(M)\to \mu_{g}(M)=\mu_{\Omega}(M)$
(note that our metrics do not not satisfy the bounds~\eqref{eq:uniform_bounds_g}
discussed in Remark~\ref{remallen-sormani}). If RM convergence were to hold, then~$(M,g_{n})$ would converge in the RM sense to both~$(M,\Omega)$ and~$(M,g)$. Then, by Theorem~\ref{prop:reconstruction} these limiting manifolds have to be isometric, which contradicts Gauss's Theorema Egregium. }} \hfill \QEDrem
\end{Example}

\begin{Example}\label{ex:noGH}\rm{
The final example is inspired by~\cite[Example 3.1]{Allen_Sormani2020},
who consider a sequence of spheres converging in the Gromov-Hausdorff sense to a manifold which is not isometric to the standard round sphere. In our example, however,
the sequence of spheres does {\em{not}} converge in the Gromov-Hausdorff sense,
but does converge in the RM sense.

    Let~$M=\mathbb{S}^{2}$ be a sphere,~$\Sigma$ the union of~$2$ perpendicular great circles on the sphere and let~$\Omega$ be the unit round metric on~$M$. Consider a sequence of metrics~$(g_{n})_{n\in\N}$ where the even elements are the standard
round metric whereas the odd elements are conformally transformed,
    \begin{align*}
 g_{2n}=\Omega \qquad\text{and} \qquad       g_{2n+1}= \Big( 1-\frac{7}{8}\:\chi_{U_{2n+1}} \Big)^{2} \:\Omega\:,
    \end{align*}
    where~$\chi_{U_{n}}$ is the characteristic function of the neighborhood~$U_{n}$, given by:
    \begin{align*}
        U_{n}:= \Big\{ x\in\mathbb{S}^{2} \:\Big|\: d_{\Omega}(x,\Sigma)\leq \frac{1}{n} \Big\}\:.
    \end{align*}
    We now compare the diameters of~$(M,g_{2n})$ and~$(M,g_{2n+1})$. Clearly,~$\textrm{diam}(M,g_{2n})=\pi$. Note that, for any point on the sphere and any~$n\in\N$,
    \begin{align*}
        d_{g_{n}}(x,\Sigma)\leq \frac{\pi}{4} \:.
    \end{align*}
    Let~$p,q\in M$ be arbitrary. With respect to the metric~$g_{2n+1}$, the distance from~$p$ to~$q$ is bounded by the sums of the lengths of the curve going from~$p$ to a point~$p'\in\Sigma$ with~$d_{g_{2n+1}}(p,p')\leq \pi/4$, from this point to a different point~$q'\in \Sigma$ with~$d_{g_{2n+1}}(q',q)\leq \pi/4$ while remaining entirely in~$\Sigma$, and finally from~$q'$ to~$q$. In formulas,
    \begin{align*}
        &d_{g_{2n+1}}(p,q)\leq d_{g_{2n+1}}(p,p')+d_{g_{2n+1}}(p',q')+d_{g_{2n+1}}(q',q)\leq \frac{\pi}{4}+2\pi\:\frac{1}{8}+\frac{\pi}{4}=\frac{3\pi}{4}\\
        &\implies \textrm{diam}(M,g_{2n+1})\leq \frac{3\pi}{4}
    \end{align*}
    Therefore, the sequence of diameters~$(\textrm{diam}(M,g_{n}))_{n\in\N}$ is not a Cauchy sequence and does not converge. This implies that the sequence~$((M,g_{n}))_{n\in\N}$ does not converge in the Gromov-Hausdorff sense (the Gromov-Hausdorff distance between two compact metric spaces is bounded from below by the difference of diameters; see, e.g.~\cite[Proposition 1.18]{Jansen}).

    Nevertheless, the sequence does converge in the regularized measure sense because~$g_{n}$ agrees with~$\Omega$ outside the shrinking neighborhood~$U_{n}$, and the sequence of metrics is (uniformly) bounded from above and below. Hence, the sequence of metrics converges to~$\Omega$ in measure and with uniform roughness, which guarantees RM convergence. \hfill \QEDrem
}\end{Example}

\begin{Remark}\rm{
 Finally, as noted in the introduction, \cite[Example 28]{BBG} provides an example of a sequence of Riemannian manifolds converging uniformly to a limiting Riemannian manifold but do not converge with respect to their considered spectral distance. In that example, all considered manifolds are smooth and the metrics satisfy uniform bounds, so Theorem~\ref{theo:C0conv_RMconv} implies that they also converge in the RM sense.
 \hfill \QEDrem
}\end{Remark}

\section{Outlook and discussion}\label{sec:discussion}
In the main part of this paper, for simplicity we restricted our attention
to the Laplacian on closed Riemannian manifolds. But our concepts
can be extended in various ways, as we now outline.

We first note that, instead of the Laplacian, one could consider {\em{other geometric
operators}} like the Dirac operator or the Hodge Laplacian.
If the operators acts on sections of a vector bundle, the operator $R^f$ takes values in the bundle,
implying that the operator $F^f(x)$ is no longer necessarily of rank one, but
is of finite rank and has a prescribed maximal
number of positive and negative eigenvalues (for details see~\cite[Definition~2.1]{Finster_Kamran}.

One of our main motivations for introducing the notions of RM convergence is that
we see the potential of adapting the methods to limits of {\em{Lorentzian manifolds}}.
We now explain a few ideas of how this can be accomplished.
Given a globally hyperbolic Lorentzian spacetime~$(M,g)$, the solution space of
the Dirac equation has the structure of a separable Hilbert space~$\H \subset H^1_{\text{loc}}
(M, SM)$. In this setting, the regularization operator is introduced as a
mapping~$R^\varepsilon \::\: \H \rightarrow C(\scrM, S\scrM)$
(where~$\varepsilon$ is the regularization length, which takes a similar role as the
function~$f \in C_c(M)$ considered above; for more details on this construction
see for example~\cite{nrstg}). 
Then the local correlation operator
and the measure are introduced similar as in in Definition~\ref{def:RM_triple} by
\[ F^\varepsilon(x) := R^\varepsilon(x)^* R^\varepsilon(x) :
\H \rightarrow \H \qquad \text{and} \quad \rho^\varepsilon := (F^\varepsilon)_* \mu_g \:. \]
Considering sequences of globally hyperbolic Lorentzian spacetimes, one can now
study the resulting sequences~$\rho^\varepsilon_n$ of measures,
similar as done in the present paper for measures coming from Riemannian manifolds.

Returning to the Laplacian on Riemannian manifolds,  we
see the following possible avenues for generalizing the presented results.
First, it seems interesting to extend our methods and results to
compact manifolds with boundary, imposing suitable boundary conditions. Secondly, concerning the assumption of compactness of the manifolds, one could consider non-compact Riemannian manifolds with finite volume and a discrete spectrum of the Laplacian.
The extension to general non-compact Riemannian manifolds seems possible in principle
but is more challenging, because one needs to treat infinite total volume as well
as the continuous spectrum.

\appendix

\section{Preliminaries on measure theory}\label{sec:preliminaries}\hfill

\vspace{0.2cm} 

We recall some useful concepts and results from measure theory. In this paper, all measures will be assumed to be non-negative. Given two measure spaces~$(X,\mu)$ and~$(\tilde{X},\tilde{\mu})$, and a measurable function~$m : X\to \tilde{X}$, the push-forward measure~$\nu:=m_{\ast}\mu$ is the measure given by
\begin{align*}
    \nu(B):=\mu(m^{-1}(B))
\end{align*}
for all measurable subsets~$B\subset \tilde{X}$. In particular, given an integrable function~$l:\tilde{X}\to \R$, this implies that 
\begin{align}\label{eq:push_forward_measure}
    \int_{\tilde{X}}l \;d\nu=\int_{X} l\circ m \;d\mu \:.
\end{align}
A sequence of finite Borel measures~$(\mu_{n})_{n\in \N}$ on a topological space~$X$ is said to {\em{converge weakly}} to the Borel measure~$\mu$ (denoted by~$\mu_{n}\rightharpoonup \mu$) if for all bounded continuous functions~$f:X\to\R$,
\begin{align*}
    \lim_{n\to\infty}\int_{X}fd\mu_{n}=\int_{X}fd\mu \:.
\end{align*}
The Portmanteau theorem (see \cite[Corollary 8.2.10 and Remark 8.3.1]{Bogachev}, \cite[Theorem A2.3.II]{Daley_Vere_Jones} or \cite[Proposition 4.9 and 4.16]{Tausk}) implies that if~$X$ is metrizable, then weak convergence of the sequence of finite Borel measures~$(\mu_{n})_{n\in \N}$ can be, equivalently, characterized by any of the following conditions:
\begin{align*}
    i)& \lim_{n\to\infty} \mu_{n}(X)=\mu(X)\;\textrm{and}\;\liminf_{n\to\infty}\mu_{n}(U)\geq \mu(U)  \quad\textrm{for any open set~$U\subset X$}\\
    ii)&\;\;\lim_{n\to\infty}\int_{X}fd\mu_{n}=\int_{X}fd\mu \quad\textrm{for any bounded Lipschitz function~$f:X\to\R$}
\end{align*}
Finally, if~$X$ is a separable metric space, a sequence of finite Borel measures~$(\mu_{n})_{n\in\N}$ converges weakly to a finite measure~$\mu$ if and only if
\[ d_{P}(\mu_{n},\mu)\to0 \:, \]
where~$d_{P}$ is the Prokhorov metric on the set of finite Borel measures, see \cite[Corollary A.2.5.II]{Daley_Vere_Jones}, \cite[Theorem 8.3.2]{Bogachev} or \cite[Theorem 7.8]{Tausk} for the proof. The metric~$d_{P}$ is given by (cf.\ \cite[Eq.~(7.6)]{Tausk}, \cite[Eq.~(A2.5.1)]{Daley_Vere_Jones})
\begin{align}\label{eq:Prokhorov_metric}
    d_{P}(\mu,\nu):=\inf \big\{\varepsilon>0 \:\big|\: \nu(\Omega)\leq \mu(\Omega^{\varepsilon})+\varepsilon
    \;\wedge\; \mu(\Omega)\leq \nu(\Omega^{\varepsilon})+\varepsilon \quad \forall \Omega\in B(X) \big\}
\end{align}
where for any~$\Omega \subset X$, we denote its~$\varepsilon$-ball by~$\Omega^{\varepsilon}:=\{x\in X \,|\, \textrm{dist}(x,\Omega)<\varepsilon\}$.
Moreover,~$\mu,\nu$ are finite Borel measures on~$X$, and~$B(X)$ denotes the set of Borel subsets of~$X$. Note that, if the considered measures have the same total volume (e.g.\ if they are probability measures), then one of the inequalities appearing in~\eqref{eq:Prokhorov_metric} suffices (cf.~\cite[Remark 7.4]{Tausk}).

\Thanks{{{\em{Acknowledgments:}}}} We are grateful to Brian Allen,
Olaf Müller, Claudio Paganini and Christina Sormani for helpful discussions.
We are grateful to the ``Universit\"atsstiftung Hans Vielberth'' for support.
N.K.'s research was also supported by the NSERC grant RGPIN~105490-2025.
M.vdB-S. thanks the support by the Studienstiftung des deutschen Volkes and acknowledges discussions with large language models during the preparation of this manuscript.


\begin{thebibliography}{10}

\bibitem{Acharyya} Acharyya, S. K., Chattopadhyaya, K. C., and Ghosh, P.P., \emph{Continuous functions with compact support}, Applied General Topology
(2004).

\bibitem{Allen_Sormani2019} Allen, B., and Sormani, C., \emph{Contrasting various notions of convergence in geometric analysis}, Pacific Journal of Mathematics, 303(1), 1-46 (2019).

\bibitem{Allen_Sormani2020} Allen, B., and Sormani, C., \emph{Relating notions of convergence in geometric analysis}, Nonlinear Analysis, 200, 111993 (2020).

\bibitem{Ambrosio_et_al} Ambrosio, L., Gigli, N., and Savaré, G., \emph{Gradient flows: in metric
spaces and in the space of probability measures}, Birkhäuser Basel (2005).

\bibitem{Arendt_Elst} Arendt, W., and ter Elst, A. F. M., \emph{Diffusion determines the compact manifold}, Banach Center Publications (2011).

\bibitem{drums} Arendt, W., ter Elst, A. F. M., Kennedy, J. B., \emph{Analytical aspects of isospectral drums}, Operators and Matrices (2014).

\bibitem{Bandara} Bandara, L., \emph{Rough metrics on manifolds and quadratic estimates}, Mathematische Zeitschrift, 283(3), 1245-1281 (2016).

\bibitem{Bandara_Bryan} Bandara, L., and Bryan, P., \emph{Heat kernels and regularity for rough metrics on smooth manifolds}, Mathematische Nachrichten, 293(12), 2255-2270 (2020).

\bibitem{Bandara_et_al} Bandara, L., Nursultanov, M., Rowlett, J., \emph{Eigenvalue asymptotics for weighted Laplace equations on rough Riemannian manifolds with boundary},  Annali della Scuola Normale Superiore - Classe di Scienze, 22(4), 1843-1878 (2018).

\bibitem{BBG} Bérard, P., Besson, G., and Gallot, S., \emph{Embedding Riemannian manifolds by their heat kernel}, Geometric \& Functional Analysis GAFA, 4(4), 373-398 (1994).

\bibitem{Brezis} Brezis, \emph{Functional analysis, Sobolev spaces and partial differential equations}, Vol. 2, No. 3, p. 5, New York: Springer (2011).

\bibitem{Bogachev} Bogachev, V. I., \emph{Measure theory}, Volume 1, Springer (2007).

\bibitem{Cheeger} Cheeger, J., \emph{Finiteness theorems for Riemannian manifolds}, American Journal of Mathematics , 92:61–74 (1970).

\bibitem{Citti} Citti, G., Grafakos, L., Pérez, C., Sarti, A. and Zhong, X., \emph{Harmonic and geometric analysis}, Birkhäuser (2015).

\bibitem{Clark} Clarke, B., \emph{The Riemannian~$L ^{2}$ topology on the manifold of Riemannian metrics}, Annals of Global Analysis and Geometry, 39(2), 131-163 (2011).

\bibitem{Clark2013} Clarke, B., \emph{The completion of the manifold of Riemannian metrics}, Journal of Differential Geometry, 93(2), 203-268 (2013).

\bibitem{Colbois} Colbois, B., \emph{Laplacian on Riemannian manifolds}, Notes of a series of four lectures given in Carthage (2010). 

\bibitem{Daley_Vere_Jones} Daley, D. J., and Vere-Jones, D., \emph{An introduction to the theory of point processes}, Volume I, New York, NY: Springer New York (2003).

\bibitem{nrstg} Finster, F., \emph{Causal fermion systems: A primer for Lorentzian geometers}, J. Phys.: Conf. Ser. 968, 012004 (2008).

\bibitem{Finster_Kamran} Finster, F., Kamran, N., \emph{Spinors on singular spaces and the topology of causal fermion systems}, Mem. Amer. Math. Soc. Vol. 259, No. 1251, American Mathematical Society (2019).

\bibitem{intro} Finster, F., Kindermann, S. and Treude, J.-H., \emph{Causal fermion systems: An introduction to fundamental structures, methods and applications}, Cambridge Monographs on Mathematical Physics, Cambridge University Press, Cambridge (2026).

\bibitem{Fukushima_et_al}  Fukushima, M., Oshima, Y., and Takeda, M., \emph{Dirichlet Forms and Symmetric
Markov Processes}, Second revised and extended editions, de Gruyter (2011).

\bibitem{Girouard_etal} Girouard, A., Karpukhin, M., Lagacé, J., \emph{Continuity of eigenvalues and shape optimisation for Laplace and Steklov problems}, Geometric and functional analysis, 31(3), 513-561 (2021).

\bibitem{Grafakos} Grafakos, L., \emph{Classical Fourier Analysis}, Vol. 2, Springer (2008).

\bibitem{Gromov} Gromov, M., \emph{Structures métriques pour les variétés riemanniennes}, volume 1 of Textes Mathématiques, CEDIC, Paris (1981).

\bibitem{Han_Lin} Han, Q., Lin, F., \emph{Elliptic partial differential equations}, Volume 1, American Mathematical Society (2011).

\bibitem{Honda} Honda, S., \emph{Spectral distances on RCD spaces}, Mathematische Zeitschrift, 308(4), 67 (2024).

\bibitem{Iommi_Velozo} Iommi, G., and Velozo, A., \emph{The space of invariant measures for countable Markov shifts}, Journal d'Analyse Mathématique 143.2: 461-501 (2021).

\bibitem{Jansen} Jansen, D., \emph{Notes on pointed Gromov-Hausdorff convergence}, arXiv preprint arXiv:1703.09595 (2017).
 
\bibitem{KK1} Kasue, A., and Kumura, H., \emph{Spectral convergence of Riemannian manifolds}, Tohoku Mathematical Journal, Second Series, 46(2), 147-179, (1994).

\bibitem{KK2} Kasue, A., and Kumura, H., \emph{Spectral convergence of Riemannian manifolds}, II. Tohoku Mathematical Journal, Second Series, 48(1), 71-120 (1996).

\bibitem{Kokarev} Kokarev, G., \emph{Variational aspects of Laplace eigenvalues on Riemannian surfaces}, Advances in Mathematics 258, 191-239 (2014).

\bibitem{Kufner_Opic} Kufner, A., Opic, B., \emph{How to define reasonably weighted Sobolev spaces}, Comment. Math.
Univ. Carol. 25(3), 537–554 (1984).

\bibitem{Kuwae_Shioya} Kuwae, K., Shioya, T., \emph{Convergence of spectral structures: a functional analytic theory and its applications to spectral geometry}, Communications in analysis and geometry, 11(4), 599-673 (2003).

\bibitem{Lenz_et_al} Lenz, D., Schmidt, M., Wirth, M., \emph{Geometric properties of Dirichlet forms under order isomorphisms} arXiv preprint arXiv:1801.08326 (2018).

\bibitem{Mondino_Ryborz} Mondino, A., Ryborz, V., \emph{On the equivalence of distributional and synthetic Ricci curvature lower bounds}, Journal of Functional Analysis, 289(8), 111035 (2025).

\bibitem{Paganini} Paganini, C. F., \emph{Quantum reference frames and correlation geometry}, Classical and Quantum Gravity, 43(16), 165011 (2026).

\bibitem{Schmudgen} Schmüdgen, K., \emph{Unbounded operator algebras and representation theory}, Birkhäuser (2013).

\bibitem{Sormani_Wenger} Sormani, C., Wenger, S., \emph{The intrinsic flat distance between Riemannian manifolds and other integral current spaces}, Journal of Differential Geometry (2011).

\bibitem{Tausk} Tausk, D.V., \emph{Weak$^{\ast}$ topology for the space of finite measures on a topological space}, Notes \url{https://users.ime.usp.br/~tausk/texts/WeakTopologyMeasures.pdf} (2017)

\end{thebibliography}
\end{document}